\documentclass[12pt]{article}
\usepackage{amsmath,amssymb,amsthm}
\usepackage{colortbl}
\usepackage{tikz}
\usepackage{booktabs}
\usepackage[inline]{enumitem}
\usepackage{algorithm}
\usepackage{algorithmic}
\usepackage{multirow}
\usepackage{bbm}
\usepackage{longtable}
\usepackage{geometry,palatino,latexsym}
\usepackage{caption}
\usepackage{subcaption}
\usepackage{natbib}
\usepackage{titling}
\usepackage{xcolor}
\usepackage{comment}
\usepackage{url}
\usepackage[T1]{fontenc}
\usepackage[utf8]{inputenc}

\DeclareMathOperator*{\argmax}{argmax}

\DeclareMathOperator*{\Var}{V}
\newcommand{\real}{\mathbb{R}}

\newcommand{\set}[2]{\left\{#1 \; \left|\;\; #2 \right.\right\}}
\newcommand{\abs}[1]{\left|#1\right|}
\newcommand{\card}[1]{\abs{#1}}
\newcommand{\vectornorm}[1]{\left|\left|#1\right|\right|}
\newcommand{\ngg}[1]{{\color{black}#1}}
\newcommand{\tgg}[1]{{\color{black}#1}}

\newtheorem{theorem}{Theorem}
\newtheorem{remark}{Remark}
\newtheorem{assumption}{Assumption}

\newtheorem{proposition}[theorem]{Proposition}

\author{Tatyana Chernonog\thanks{\text{tatyana.chernonog@biu.ac.il}, Department of Management, Bar-Ilan University} \and Noam Goldberg\thanks{\text{goldnoam@bgu.ac.il}, Department of Industrial Engineering \& Management, Ben-Gurion University of the Negev
}}
\title{%Display-Constrained 
Conic Reformulations and Lagrangian Decomposition for the Multiproduct Newsvendor Problem with a Fixed-Cost Budget Constraint
} 

\date{}
\begin{document}
\maketitle
\begin{abstract}
A multiproduct newsvendor problem is considered in which a retailer simultaneously selects the product types to carry and their order quantities, subject to \ngg{a shared inventory-capacity constraint and a separate} budget for the fixed costs of introducing product types. The product-type constraint leads to a mixed-integer program. We show that the problem is \ngg{NP-hard for any demand distribution}, and that its cardinality-constrained special case is \ngg{NP-hard for bounded or discrete demand distributions}. We derive \ngg{a convex conic formulation for triangular demand, which otherwise has a nonconvex cubic objective, and} mixed-integer second-order cone formulations, strengthened \ngg{by the perspective reformulation}, for uniform, triangular, and distribution-free demands. The distribution-free model is extended with a \ngg{mean-normalized} variance \ngg{penalty that, for independent demands,  upper-bounds the variance of total profit under every demand distribution with given means and variances}. \ngg{We further propose a Lagrangian cut method that decomposes the problem by product for any fixed product selection. %In computational experiments with up to 700 products, 
The Lagrangian cut method outperforms state-of-the-art solvers applied to the conic formulations, while the perspective reformulation is effective for uniform demand.}  
 %solves all instances in %under 1.5 seconds on average
 On real, publicly available retail data, the variance-\ngg{penalized} distribution-free model outperforms the uniform and triangular demand models and, \ngg{with fixed training windows, marginally} outperforms an empirical data-driven benchmark extended with the fixed-cost budget.
\medskip

\end{abstract}

%\pagenumbering{gobble} 
%\begin{abstract}
%{\noindent}A multi-product newsvendor problem is considered where a retailer has to simultaneously determine the most profitable subset of product types %(an assortment) 
%to  carry as well as optimal order quantities of these products,  
%subject to a limited budget for introducing new product types where each such introduction involves a fixed cost. The product types constraint leads to a mixed-integer program, so the computational complexity of this problem is established in its general form, as well as a special case of a the cardinality constrained problem. 
%Next, second-order cone formulations are developed to strengthen the big-M mixed-integer nonlinear programming   formulations in the case of uniform, triangular and distribution-free demands. Further, we introduce a variance-constrained distribution-free model. Using demands that are estimated based on real, publicly available (benchmark) retail data the model outperforms not only the uniform and triangular distributed demands models but also, in some cases, an empirical data-driven multiproduct newsvendor model extended to incorporate the 
%fixed-cost constraint.  
%\medskip
%{\bf \noindent Keywords:} Multiproduct newsvendor,  distribution-free newsvendor, data-driven newsvendor, MINLP, SOCP, perspective relaxation
%\end{abstract}

%\clearpage
%\pagenumbering{arabic} 

%\author{}
%\maketitle
%\vspace{-2cm}
\section{Introduction}\label{sec:intro}

Consider a single-period $n$-product newsvendor problem with product set\\ $N=\{1,\ldots,n\}$. Each unit ordered of product $i\in N$ requires a single unit of storage (or other resource) out of a total budget or capacity $C$. The newsvendor determines the optimal order quantity. The demand for each product $i$, denoted $D_i$, is a random variable defined over its support $[a_i,b_i]$  and density function $f_i$. %with a distribution function $F_i(\cdot)$ and density $f_i(\cdot)$.
For each product $i\in N$, the sale price, purchase cost, salvage value are defined by $p_i$, $c_i$, and $s_i$, respectively. It is assumed that $p_i > c_i > 0$ and $c_i > s_i$ hold for each $i\in N$. 
A standard (single product) newsvendor problem is to determine the order quantity that maximizes the sum of the expected revenue from units actually sold,  $p_i E \min \{x_i,D_i\}$, plus the expected recovered salvage value $s_i E[(x_i-D_i)_+]$,  where $(\cdot)_+=\max\{0,\cdot\}$, less the expected purchasing costs $c_ix_i$. 
So, the basic single product problem is to maximize
\begin{align*}
& %p_i E\min\{x_i,D_i\}
p_i\left(\int_0^{x_i} tf_i(t)dt + x_i\int_{x_i}^\infty f_i(t) dt \right) + s_i\int_{0}^{x_i}(x_i-t)f_i(t)dt %&& &&\\ &  
-c_ix_i.
%&& = &&
%p_i E[D_i] + s_i\int_{0}^{x_i}(x_i-t)f_i(t)dt \\
%& && && -p_i\int_{x_i}^{\infty}(t-x_i)f_i(t)dt -c_ix_i. 
\end{align*}
Using the identity 
%\begin{align*}
$\int_{0}^{x}tf(t)dt=%tF(t)|_{0}^{x}-\int_{0}^{x}F(t)dt=xF(x)-\int_{0}^{x}F(t)dt=
x\int_{0}^{x}f(t)dt-\int_{0}^{x}F(t)dt$, 
%\end{align*} 
and the fact that the integral over the entire support equals one, the profit function thus equals
\[
(s_i-p_i)\int_0^{x_i} F_i(t)dt + (p_i-c_i)x_i.
\]
%Then, an equivalent maximization objective,  the expected profit from ordering $x_i$ units of product $i$  is 
Similarly, the profit function for any distribution whose support is bounded from below by $a_i$ is
\begin{equation}
\label{PROFITEQ}
\pi_i(x_i)=\begin{cases}
 (p_i-c_i)x_i & 0\leq x_i \leq a_i\\
 (s_i-p_i) \int_{a_i}^{x_i}F_i(t)dt+(p_i-c_i)x_i & a_i < x_i. 
\end{cases}
\end{equation}

The multiproduct newsvendor problem (MPNVP) appears to have been studied first by~\cite{Hadley63}. It arises when the vendor has a limited budget or storage space for the ordered quantities. More recently it has been studied by several authors ~\citep{Lau96,Erlebacher00,AbdelMalek07,Chernonog2018,xie2018optimal}. In particular,~\citet{AbdelMalek07} formulate the problem as a tractable convex quadratic program for multiproduct newsvendor with uniform demand distributions \ngg{and use such distributions as a proxy to approximate the optimal solution under} exponential and normal demand distributions. % In particular,~\cite{AbdelMalek07} formulate the problem as a tractable convex quadratic program for multiproduct newsvendor with uniform demand distributions and using such distributions as a proxy to approximate the optimal solution with exponential and normal demand distributions. %[mention error with the uniform demand distribution?]
\cite{Erlebacher00} considers a multi-item newsvendor problem with a single capacity constraint and developed three heuristics for this problem that are computationally simple and intuitively appealing. \cite{Lau96} develop an efficient solution algorithm for %multiproduct newsvendor problem
MPNVP with one or more capacity constraints when the products' demand distributions are unbounded. \cite{Chernonog2018} consider a multi-item newsvendor problem with side constraints and common continuous demand distributions that are bounded\tgg{,} implying that the items’ profit functions are %nondifferentiable
\tgg{not twice differentiable}. The authors proposed an efficient solution algorithm for uniform and triangular demand distributions. 
Compared with that work, in the current paper we propose second-order cone formulations to model the optimization problem, as well as a distribution-free model. Further, additional constraints are introduced that give rise to a challenging mixed-integer problem that follows up and extends the continuous models considered in~\cite{Chernonog2018}. % and number of products is large.
For a survey of single period newsvendor models including the MPNVP the reader may refer to~\cite{Khouja99}.

%We now consider 
The extension of the standard MPNVP that is the subject of the current paper arises when there are fixed costs that are associated with introducing product types and there is a limited budget for this purpose in addition to the budget for the variable inventory costs.
For example, other than a limited storage space, 
%Suppose that the 
a retailer (newsvendor) also has a limited  %space %(or other resource)
%for displaying
budget for introducing different product types, for example such a budget may represent the showroom display space when every product being sold must be displayed in the showroom. Let $K>0$ denote %the capacity of the display 
this fixed-cost budget%resource
. Further, let $0 < k_i \leq K$ denote the space (or cost) required by each product $i\in N$. Since 
each product %must be displayed
incurs a fixed cost %in order to be sold, 
once introduced, the retailer has to select a feasible subset of the products to order, and the marginal profit of unordered products (which excludes the fixed cost) need not be less than that of ordered products. This is in contrast with a property of standard multiproduct newsvendor which is exploited by specialized algorithms for solving it~\citep{Chernonog2018}. In particular, as a consequence of~\cite[Corollary 5]{Chernonog2018}, in the absence of fixed costs, with a single budget constraint there is a single product with the least marginal profit of all ordered products, whose marginal profit must be at least that of each of the unordered products. %This extension is motivated by common in practice showroom strategy which is recently widely applied in a omnichannel retailing. Showrooms only display products for customers to inspect before they purchase online, removing fulfillment from physical stores~\citep{gao2022effect}. 

%Other than representing a 
In practice, in addition to the warehouse storage space constraint present in standard multiproduct newsvendor formulations~\citep{Lau96,AbdelMalek07,Chernonog2018} the new fixed-cost budget may restrict the display space according to the limited showroom for displaying products, for example, cars that must be displayed in a dealership's showroom in order to be sold. %a different natural  interpretation of this constraint is a
Alternatively, this constraint represents a limited financial budget for introducing new product types where each such introduction involves a fixed cost. Incorporating %the associated %space 
this new fixed-cost budget constraint, which may often be encountered in practice, in the %standard 
MPNVP leads to a much more challenging mixed-integer programming formulation. %An additional,

\cite{Moon00} consider the multi-item newsvendor problem with a fixed ordering cost, but this cost appears as a part of the objective function in their model. They develop a dynamic program as well as heuristics  to solve this problem. They do not formally analyze the running time of the DP but observe that it has a large number of states (it is not polynomial in the input). They conjecture that their problem is NP-hard. %Also related, assortment and display optimization problems arise when the vendor must decide which variety of possibly substitutable products and models should be stocked and displayed, respectively, in order to maximize profits~\cite{Koek2007}.%,Goyal2016,Aouad2021}. 
%Goyal et al.~\cite{Goyal16} consider the hardness and approximation of an assortment problem with stochastic dynamic substitution, with customers that may substitute their most preferred products based on stock outs.
%Compared with assortment problems that do not assume any particular inventory model herein 
%Our newsvendor model %is assumed, which 
%is %then 
%also extended to include %display constraints. %The substitution effect between the products is assumed to be negligible. 
%On the other hand, 
\tgg{In our model,} the quantities ordered %are interdependent because of a
must satisfy a shared inventory storage capacity constraint and the introduction of product types, associated with nonzero quantities ordered, must also satisfy a %s are constrained due to a 
%display
fixed-cost constraint \ngg{which reflects a given budget for introducing new product types, rather than incurring such costs in the objective function as in~\cite{Moon00}}. Further, inventory decision variables are assumed to be continuous while display units are discrete. Other than cases where the inventory is naturally continuous it is %a natural
sensible to relax the inventory decision variable where the quantities are large and the combinatorial aspects are much less important than for the display aspect of the problem. \tgg{Our setting differs in an important modeling respect: the common order-quantity capacity constraint and the budget for introducing product types are modeled as two separate constraints. This separation gives rise to the binary product-selection structure studied in our conic and cutting-plane formulations.}

\tgg{More recently, \cite{brzkeczek2026multi} considers an MPNVP in which quantity-dependent purchasing costs and item-specific setup costs are charged against a single purchasing budget. The study proposes a profitability-ranking heuristic and compares it with a Lagrangian-dual heuristic. %, emphasizing computational simplicity and managerial implementation. 
In contrast, our research focuses on exact %mixed-integer conic formulations and an exact cutting-plane algorithm 
solution methods for a setting in which the %physical 
inventory-capacity constraint and the product-introduction budget are modeled as separate constraints. Thus, although the problems are closely related, they differ both in their resource structure and in their solution methodology.} \tgg {Fixed costs have been studied in a few MPNVP studies and appear to be perhaps even more common as budget and shelf space constraints in related assortment problems. %,  
%Related assortment-planning and data-driven studies 
%address complementary but different research questions. 
\cite{kok2007demand} 
jointly consider assortment selection and inventory decisions when customers may substitute among products. In their model the selected set of products is subject to a shelf-space constraint with integer decision variables. Their approach first estimates product demand and substitution behavior and then applies an iterative optimization heuristic to determine the assortment and inventory levels. In their iterative approach the demand independent model is solved as an auxiliary subproblem. Their computational experiments report solutions within a half-percent of the optimum on average. %, and their retail application illustrates the potentially substantial value of explicitly accounting for substitution. 

Recently\tgg{,} much of the literature of both multiproduct newsvendor and assortment \tgg{problems} has focused on data-driven models. \cite{muller2025data} develop a data-driven
multiproduct inventory approach that explicitly accounts for customer
substitution and evaluate it using synthetic and real retail data. They consider a \ngg{mixed-integer linear program (MILP)} for maximizing a nonconcave profit objective associated with the data-driven newsvendor model with demand substitution.   
%,while 
\cite{yang2023data} map 
high-dimensional and mixed-frequency demand
features directly to replenishment decisions using machine-learning and
regularization methods. These studies demonstrate the value of modeling
substitution and incorporating rich demand information. Our setting is
deliberately different: product demands and expected-profit functions are
separable, and excluding or stocking out a product does not transfer its
demand to another product. Moreover, the empirical formulation considered
later in the paper is used as a transparent sample-average benchmark rather
than as a high-dimensional feature-based learning framework. Thus, our
research question concerns the optimization consequences of a separate
fixed-cost budget, rather than substitution-aware assortment design or
feature-rich demand learning.}

%A cardinality constraint is a special case of the display constraint that we consider when its coefficients are all ones.
\tgg{From a mathematical-programming perspective, the product-introduction
budget also encompasses the cardinality-constrained case, obtained when
the fixed-cost coefficients are equal to one.} Such constraints  have been applied in the literature to various machine learning~\citep{Chan2007,Goldberg2013,pilanci2015sparse,Dey2022} as well as portfolio optimization~\citep{Bienstock1996,Bertsimas1999,Gunluk10} models. The problems involved are typically mixed-integer programs (MIPs) or their continuous relaxations. The challenge of solving such problems whether exactly (as MIPs) or approximately in practice relates to %the
\ngg{having large} continuous \ngg{relaxation %s being tight
gaps}, accordingly the  MIP formulation being ``weak''. One of the methods of choice for strengthening the formulations is known as the perspective relaxation, which involves cutting planes or a conic reformulation; see~\cite{Frangioni2006} and~\cite{Gunluk10}, respectively.

Conic optimization has \ngg{recently been} applied to more accurately model production planning where linear models have been traditionally used as relaxations of inherently nonlinear models~\citep{Gopalswamy2021}.  
Similarly the MPNVP, even in the absence of fixed costs%and/or display constraints
, is inherently nonlinear and its form depends on the demand distribution. A general approach for multiproduct newsvendor is a specialized algorithm that may rely on an oracle for computing CDF derivatives~\citep{Lau96}, but special care may be needed for bounded distributions~\citep{Lau96,Chernonog2018}. A mixed-integer second-order cone model has also been proposed in the context of an MPNVP~\citep{abdel2017risk}. The authors in this work consider a multiproduct problem where a subset of the products need to be selected, each to be sold in a subset of a given set of markets, while maximizing a CVaR-based objective. As opposed to the problem under consideration, their formulation does not include any joint capacity constraints. The second-order cone constraint in their model arises from the joint variance (risk) penalty term in the objective. In our models second-order cone constraints arise from \ngg{convexification} of the nonlinear newsvendor objective for several demand distributions (uniform, triangular, and distribution-free settings different from the normal distribution as in~\cite{abdel2017risk}) and the perspective relaxation that applies to nonlinear formulations involving also binary indicator variables. Conic optimization also arises in other robust supply chain and inventory optimization problems; see for example~\cite{feng2022robust}.

%This approach however may not allow the solution using an off-the-shelf optimization solver and/or to easily incorporate additional constraints. 
%Instead, for particular demand distributions of a given form, the multiproduct newsvendor problem can be formulated as a mathematical program. %which
%Such an approach also
In contrast to specialized algorithms~\citep{Lau96}, modeling MPNVPs as mathematical programs allows for easily incorporating additional constraints and solving the problem using off-the-shelf optimization solvers. For example, with uniformly distributed demands the resulting formulation is a convex quadratic program~\citep{AbdelMalek07,Chernonog2018}.  It is relatively straightforward to cast convex quadratic programs as second-order cone programs (SOCP). Moreover, perhaps less straightforward, by applying the tower-of-variables technique, lifting the original formulation to a higher dimension, it may also be possible to represent higher order polynomials using second-order conic constraints~\citep{ben2001lectures,Alizadeh03}. %In the following, we introduce an SOCP model %is %also developed for triangular distributed demands based on such techniques. As far  as we are aware, even in the absence of %display a fixed-cost constraint, %as a simple multiproduct newsvendor problem, this is a novel formulation of multiproduct newsvendor with triangular distributed demands as a convex mathematical program.  

\tgg{%Against
\ngg{Given} this background, the paper makes five main contributions.
First, we introduce a convex
conic representation of MPNVP with triangular-demand distributions, otherwise having a globally nonconcave cubic maximization objective~\citep{Chernonog2018}.
Second, we extend MPNVP to have a
budget for the fixed costs of introducing product types, which is imposed separately from the common order-quantity capacity constraint. Third, we derive
mixed-integer conic formulations for uniform, triangular, and
moment-based distribution-uncertain demand settings. Fourth, %we establish
%submodularity of the product-subset value function and 
we derive %decomposition scheme with cutting-planes %formulation 
a Lagrangian cutting-plane (decomposition) method 
that can be implemented through lazy
constraints. Finally, we compare the big-M, perspective, and
%cutting-plane approaches
the Lagrangian cut method computationally and evaluate the model-based
formulations against a transparent empirical benchmark.}

\section{The Baseline Model}
Note that all of the problem's input parameters are $n$-dimensional vectors, particularly $k,p,c,s,a,b\in\real^n$. Further, in addition to the standard newsvendor assumptions on these parameter values in Section~\ref{sec:intro} it is assumed that %$k > 0$ and 
$b \ngg{\geq} a\geq 0$. The retailer's optimization problem of maximizing the expected profit, %subject to the storage and display capacity constraints is
\begin{subequations}
\label{MULTPRODNAIVE}
\begin{align}
& \max && \sum_{i\in N}\pi_i(x_i)\label{MULTPRODOBJ}\\
& \text{s.t.} &&  x_i\leq M_iz_i && i\in N \label{constr:BIGM}\\
& &&\sum_{i\in N}x_i\leq C \label{constr:CAPACITY}\\
& && \sum_{i\in N}k_iz_i \leq K \label{constr:PRODUCTYPE}\\
%& && \sum_{i\in N}\sigma^2_{\pi_i}(x_i)\leq V\\
& && x\geq 0, z\in\{0,1\}^n.\label{NAIVECONSLAST}
\end{align}
\end{subequations}
\noindent 
\ngg{Constraint~\eqref{constr:CAPACITY} is the standard ordered quantity storage capacity  constraint. Constraint~\eqref{constr:PRODUCTYPE} is the fixed-cost product-type (e.g., display) budget constraint. } 
%Here 
$M_i$ is a large constant -- its magnitude affects the strength of this formulation. Then, for each $i\in N$, $z_i$ is a binary decision variable that indicates whether product $i$ is ordered. A sufficient lower bound on the value of the, so-called, big-M constants (the $M_i$'s) is discussed in the following. Also discussed and compared using experiments are alternative formulations to~\eqref{MULTPRODNAIVE} that may require the use of fewer and/or smaller such constants.

\ngg{Throughout we use only the following property of the profit functions.
\begin{assumption}\label{ass:concave}
For each $i\in N$, $\pi_i:\mathbb{R}_+\to\mathbb{R}$ is continuous and
concave with $\pi_i(0)=0$ and $\pi_i$ attains its maximum over $\real_+$. 
\end{assumption}}

The next proposition establishes that it suffices to set $M_i\geq x^U_i$ where $ x^U_i$ is the optimal order quantity of the unconstrained (single-product) newsvendor for product $i\in N$. In the following $x_i^U$ will denote the unconstrained single product newsvendor optimum where the demand distribution assumptions are given in the context. In particular, the cases of the uniform, triangular and distribution-free demands are studied in the current paper. In general, the following proposition holds.
\begin{proposition}\label{prop:xbound}
	Let $x^*$ be an optimal solution of~\eqref{MULTPRODNAIVE} and let $x^U$ be %an
    \ngg{the (component-wise) largest} optimal solution of the relaxation of~\eqref{MULTPRODNAIVE}, which relaxes both constraints~\eqref{constr:CAPACITY} and~\eqref{constr:PRODUCTYPE} (the unconstrained problem which separates into the single product problems). Then, $x^*\leq x^U$. 
\end{proposition}
\begin{proof}
For a set of product types selected, the support of $x^*$, $S\subseteq N$, by first order KKT optimality conditions for each $i\in S$, 
	\[
	\partial \pi_i(x^*_i)/\partial x_i - \nu = 0 = \partial \pi_i(x^U_i)/\partial x_i
	\]	where $\nu \geq0$ is a Lagrange multiplier of constraint ~\eqref{constr:CAPACITY}. By the concavity of $\pi_i$ over $[0,\infty)$, it follows that $x^*_i \leq x^U_i$ for each $i\in S$. It is also straightforward that $x^*_j = 0 \leq x_j^U$ for all $j\in N\setminus S$.  
\end{proof}
\noindent Note that the magnitude of $M_i$ for $i\in N$ directly affects the tightness of the continuous relaxation of~\eqref{MULTPRODNAIVE} so that the result of Proposition~\ref{prop:xbound} helps to keep $M_i$ as small as possible given the input data for each particular product.

We now analyze the computational complexity of the problem and then consider particular demand distributions, for which the problem can be modeled as a convex mixed-integer nonlinear program (MINLP). In addition we explore the distribution-free setting which we are also able to model as a convex MINLP having the same form of~\eqref{MULTPRODNAIVE}. 

\section{Complexity of the Problem}

%Let $poly(n)$ denote the set of all polynomial functions in variable $n$. 
The following proposition establishes the hardness of~\eqref{MULTPRODNAIVE}. 

\begin{proposition}\label{prop:complex1}
%Suppose that for all $i\in N$, %$a_i, b_i\in O(poly(k_i))$ for each $i\in N$ and 
%$\int_{-\infty}^{F_i^{-1}(\gamma)}tf_i(t)dt$ for some $\gamma\in(0,1)$ can be evaluated in polynomial time in $\frac{\log(E[D_i])}{\epsilon}$ with error $\epsilon > 0$.  
The problem~\eqref{MULTPRODNAIVE} is NP-hard. Further, it is NP-hard even with $s_i=0$, for all $i\in N$, a nonbinding capacity constraint (large $C$), \ngg{and any fixed demand distribution with CDF $F$, common to all products, such that $P[D \leq 0] < 1$.} 
%\ngg{and a demand distribution for which the single product newsvendor has a closed-form solution (of the form $x^U_i=F^{-1}(\gamma)$ for some $0<\gamma<1$)}. 
%, and uniformly distributed demands \ngg{in [0,1]}.
\end{proposition}
\begin{proof}
Consider an instance of the %subset sum problem with integers $q_1,\ldots,q_n$ and $Q$. 
binary knapsack problem with $n$ items, profits $r_1,\ldots,r_n$ and weights $w_1,\ldots,w_n$ and weight bound $W$. Then 
%The subset sum problem is to determine whether there exists an $S\subseteq\{1,\ldots,n\}$ for which $\sum_{i\in S}q_i=Q$. 
construct an instance of problem~\eqref{MULTPRODNAIVE} with $k_i=w_i$ for $i\in N$ and $K=W$. %\ngg{Letting $\gamma=(p_i-c_i)/p_i$, $x^U_i=F_i^{-1}(\gamma)$, }
First, fix some \ngg{rational} $\gamma\in(\ngg{P[D\leq 0],}1)$. 
Next, for each $i\in N$, let $p_i = \ngg{r_i}$, %\frac{2r_i}{\gamma^2}$,  
let $c_i=(1-\gamma)p_i$, 
%\gamma r_i$, 
and $s_i=0$. Then, %$x_i^U=F^{-1}(\gamma)$ for all $i\in N$. 
\ngg{the common optimal unconstrained order quantity,}  $\ngg{x^*:=}x^U_i=F^{-1}\left((p_i-c_i)/p_i\right)=F^{-1}(\gamma)$,   
%Also for $i\in N$, let $D_i\sim U[0,1]$, so $x^U_i=\gamma$. 
for each $i\in N$. \ngg{Next, observe that}
\begin{align*}
\pi_i(x^U_i) & =
(p_i-c_i)x^* - p_i \int_{0}^{x^*}F(t)dt \\
& \ngg{= r_i\bigg(\gamma x^* -  \int_{0}^{x^*}F(t)dt\bigg)}
% & \ngg{= r_i\bigg(F(x^*)x^* - \int_{0}^{x^*}F(t)dt\bigg)}
%= r_i\int_{0}^{x^*}tf(t)dt
=r_i \ngg{G}, 
\end{align*}
%where $\gamma_i$ satisfies $g_i(\gamma_i)=\left[\int_{-\infty}^{F^{-1}_i(\gamma_i)}tf(t)dt\right]^{-1}= 1$. $\gamma_i$ can be determined by bisection as  for each $i\in N$, $g_i$ is continuous and it monotonically decreases in $\gamma_i$ on $(0,1)$. An $\epsilon$-approximate solution can be determined in $\log \left(nq_iE[D_i]\right)$ bisection iterations. Hence the reduction is polynomial time. Also, for each $i\in N$, the setting of $p_i$ satisfies $q_i(1-\frac{1}{nq_i}) < p_i < q_i(1+\frac{1}{nq_i})$. 
%Further, for each $i\in N$, $\pi_i(x^*_i)\leq p_i E[D_i]$.
%Also, 
%\[\int_{0}^{F^{-1}_i(1-1/p_i)}tf(t)dt\geq \frac{F(F^{-1}_i(1-1/p_i))}{F^{-1}_i(1-1/p_i)}=\frac{p_i-1}{p_iF^{-1}_i(1-1/p_i)}.
%\]
%Then, the fact that the budget constraint is redundant, with $C>\sum_{i\in N}c_i$, ensures that for every $x^*,z^*$ that is optimal to~\eqref{MULTPRODNAIVE}, if $z^*_i=1$ then $x^*_i=x^U_i$. So, the optimal objective value is
%\[
%\abs{\sum_{i\in N}\pi_i(x^*_i)-\sum_{i\in N}q_ix^*_i}\leq \frac{\sum_{i\in N}z^*_i}{n}<1.
%\] Since $x^*$ is optimal for the relaxation of~\eqref{MULTPRODNAIVE} and $(x^*,\mathbbm{1})$ with 
\ngg{where $G=\int_{0}^{x^*}(\gamma-F(t))dt>0$ since $F(t)<\gamma$ for $t<x^*$ and $x^*>0$ because $F(0)=P[D\leq 0]<\gamma$.}
%E[D|D\leq x^*]\cdot P[D\leq x^*]$
Now, for $C\geq n\ngg{x^*}$ it is straightforward that constraint~\eqref{constr:CAPACITY} is nonbinding and then \ngg{(for $M_i=x^*$ for all $i\in N$)} formulation~\eqref{MULTPRODNAIVE} is equivalent, \ngg{other than multiplication of the objective by constant $G$,} to the binary knapsack problem.  %$\max\set{\sum_{i\in N}r_iz_i}{\sum_{i\in N}w_iz_i\leq W}$. 
%Hence, every feasible solution $x,z$ with objective value $\sum_{i\in N}\pi_i(x_i)$ corresponds to a feasible knapsack solution $z$ (as constraint~\eqref{constr:PRODUCTYPE} is  the knapsack constraint and is satisfied)  with objective $2\sum_{i\in N}\pi_i(x_i)/\gamma^2=r_i$. So, 
%$z$ is an optimal to \eqref{MULTPRODNAIVE}  if and only if it is optimal to the given knapsack instance. 
\end{proof}
%\ngg{
%\begin{align*}
%\pi_i(x^U_i) & =
%(s_i-p_i) \int_{a_i}^{x^U_i}F_i(t)dt+(p_i-c_i)x^U_i=\ngg{\frac{2r_i}{\gamma^2}\left(
%-\left[t^2/2\right]_0^\gamma+(1-(1-\gamma))\gamma\right)} 
%= r_i.
%\end{align*}
%} %the NP-hardness of problem~\eqref{MULTPRODNAIVE}.} 
%\ngg{Proposition~\ref{prop:complex1} proves the NP-hardness of our problem for any demand distribution with (invertible $F$ and) general fixed-cost coefficients.} 
\tgg{Thus, with general fixed-cost coefficients, problem (2) is NP-hard for any demand distribution, in particular for uniform and triangular demands.}
The cardinality constrained case is problem~\eqref{MULTPRODNAIVE} with $k_i=1$ for all $i\in N$. For bounded demand probability distributions the NP-hardness of this case is established by the following proposition. 
\begin{proposition}\label{prop:complex2}
	The cardinality-constrained case where $k_i=1$ for all $i\in N$ is NP-hard for bounded or discrete demand probability distributions.
\end{proposition}
\begin{proof}
	Consider an instance of an NP-hard cardinality-constrained continuous knapsack~\citep{FariasJr2003},
	\[
	\max_{0\leq y\leq u}\set{\rho^T y}{\ngg{\eta}^T y\leq B, \text{at most $K$ variables positive}}.
	\]
	This instance reduces to one of problem~\eqref{MULTPRODNAIVE} with $k_i=1$ for all $i\in N$ and bounded demand distributions\ngg{, each} with support $[a_i,b_i]$. In particular, let $C=B$, %and for each $i\in N$ 
	and for each $i\in N$, let $a_i=b_i=\ngg{\eta_i}u_i$, \tgg{i.e., demand $D_i =\ngg{\eta_i}u_i$
    is deterministic (a degenerate %discrete 
    distribution), }  $c_i=\ngg{\eta_i}$,  $p_i = \rho_i/\ngg{\eta_i}+\ngg{\eta_i}$\ngg{, and $s_i=0$}. The resulting problem~\eqref{MULTPRODNAIVE} is a cardinality-constrained continuous knapsack in variables $x_i \in [0,  \ngg{\eta}_iu_i]$ with a constraint coefficient vector of all ones (constraint~\eqref{constr:CAPACITY}), cardinality constraint~\eqref{constr:PRODUCTYPE},  and %profit coefficients given by the ratios 
	$\pi_i(x_i)=(p_i-c_i)x_i=\rho_i/\ngg{\eta_i}x_i$, for all $i\in N$. It is straightforward that the underlying continuous knapsack problem in variables $x$ is equivalent to the one in variables $y$, and hence also the cardinality-constrained instances are equivalent. 
\end{proof}

\ngg{\section{Capacity-Based Lagrangian Cuts\label{sec:cuts}}} % - Submodularity}

%We now show that 
\ngg{Isolating the continuous MPNVP for a given choice of products we %obtain a set 
define function \emph{$\phi(z)$ as the optimal objective value of the continuous problem in $x\geq 0$, \eqref{MULTPRODOBJ}-\eqref{constr:CAPACITY},  
%\eqref{MULTPRODNAIVE}
for fixed $z$}. }
\begin{comment}
We now show that isolating the continuous MPNVP for a given choice of products we obtain a set function $f(\cdot)$ for which we establish an important diminishing returns property. 
For $S\subseteq N$ define the \emph{product subset value function}
\begin{equation}\label{eq:fS}
  f(S) \;=\; \max_{x\geq 0}\Big\{ \sum_{i\in S}\pi_i(x_i)
    \;:\; \sum_{i\in S} x_i \le C\Big\},
  \qquad f(\emptyset)=0 .
\end{equation}
From Assumption~\ref{ass:concave} it follows that $f$ is nondecreasing with
$f(\emptyset)=0$. We now show that $f$ has diminishing marginal returns: for all
$S\subseteq R\subseteq N$ and $j\in N\setminus R$,
\begin{equation}\label{eq:dimret}
  \rho_j(R)\;\le\;\rho_j(S),\qquad \text{where}\qquad \rho_j(T):=f(T\cup\{j\})-f(T).
\end{equation} For set function $f$ on a finite ground set $N$ this property is known as \emph{submodularity}.
\end{comment}   
\ngg{For $i\in N$ and $\nu\ge 0$ let
\begin{equation}\label{eq:conj}
  \pi^*_i(\nu) \;=\; \max_{x\geq 0}\big\{\pi_i(x)-\nu x\big\} .
\end{equation}
Here $\nu$ plays the role of a price charged per unit of the capacity
consumed, and $\pi^*_i(\nu)$ is the best profit product $i$ can earn at that
price.  %Three properties are immediate from \eqref{eq:conj}: $\pi^*_i$ is
%finite and attained (the feasible set is compact and $\pi_i$ is continuous);
Note that $\pi^*_i$ is nonincreasing in $\nu$. %, %since $x\ge0$; and $\pi^*_i(\nu)\ge\pi_i(0)=0$.
The following proposition characterizes the dual convex program for evaluating %$f(S)$ 
the objective for any fixed choice of products selected given by $z$. %product subset $S\subseteq N$. 
\begin{proposition}
\label{lem:dual}
Let $C>0$, $M_i\geq x^U_i$ for all $i\in N$, and suppose that Assumption~\ref{ass:concave} holds.  Then for every $z\in \{0,1\}^n$, 
%S\subseteq N$,
\begin{equation}\label{eq:dualrep}
  \phi(z)\;=\;\min_{\nu\ge 0}\;\Big\{\,\nu C+\sum_{i\in S(z)}\pi^*_i(\nu)\,\Big\},
\end{equation}
where $S(z)$ is the support set of $z$, and the minimum is attained.
\end{proposition}

\begin{proof}
%Problem \eqref{eq:fS}
First observe that $\phi(z)$ maximizes a concave function over a compact convex set. For convenience let $S=S(z)$ 
and observe that $x$ with $x_i\in (0,C/\card{S})$ for each $i\in S(z)$, strictly satisfies the constraint, so Slater's
condition holds. This further implies that strong duality holds. %there is no duality gap. %when that constraint alone is
%dualized.  
Since both the objective and the coupling constraint are
separable, the inner maximization of the Lagrangian
$\sum_{i\in S}\pi_i(x_i)-\nu\big(\sum_{i\in S}x_i-C\big)$ %splits
is separable by product
and yields exactly $\nu C+\sum_{i\in S}\pi^*_i(\nu)$, which %gives
implies \eqref{eq:dualrep}.  The dual objective is convex and continuous in $\nu$,
and since $\pi^*_i\ge0$ and $C>0$ it tends to $+\infty$ as $\nu\to\infty$,
so the minimum is attained.
\end{proof}}

\ngg{\paragraph{Proposed cuts.} We implement \emph{Lagrangian cuts}%using the %value-function decomposition principle underlying that of %Ref(OA+BC) of
, which are generalized Benders optimality cuts~\citep{Benders1962,Geoffrion1972}; see also~\cite{federgruen1984combined} as an example in the context of inventory problems. In our setting, the dual representation~\eqref{eq:dualrep} directly provides affine upper bounds on %the continuous %perspective 
%allocation value function:
$y=\phi(z)$, 
\begin{equation}\label{eq:dualcut}
  y \le \nu C+\sum_{i\in N}\pi_i^*(\nu)z_i,
  \qquad \nu\ge0.
\end{equation} The master problem is given by
\begin{align}
\label{form:cpm}
& \max_{y\in\real,z\in\{0,1\}^n} \set {y}{\eqref{eq:dualcut} \text{ for all }\nu\geq 0, \eqref{constr:PRODUCTYPE}}\end{align}
By Proposition~\ref{lem:dual} its optimal value equals that of~\eqref{MULTPRODNAIVE}. The cuts~\eqref{eq:dualcut} are  separated at integer $z$ (implemented as lazy constraints in standard MIP solvers as described in Section~\ref{sec:exp}). At an incumbent product selection $z$, an optimal multiplier $\nu_z$ makes \eqref{eq:dualcut} tight%at $z=\mathbbm{1}_S$
, by Proposition~\ref{lem:dual}. Consequently, the complete cut family represents the value function exactly on binary %selections
$z$. These generalized Benders cuts %connect our formulation to 
can also be related to modern work on Lagrangian cut generation~\citep{ChenLuedtke2022,ConiglioFuriniLjubic2022}. 

For an integer candidate %with selected set $S$
$z$, separation amounts to solving the scalar convex problem in~\eqref{eq:dualrep} 
%\begin{equation}\label{eq:dualseparation}
%  \min_{\nu\ge0} D_S(\nu),
%  \qquad
%  D_S(\nu):=\nu C+\sum_{i\in S}\pi_i^*(\nu),
%\end{equation}
whose optimal value is $\phi(z)$. We solve
%~\eqref{eq:dualseparation} 
this problem by bisection using the subgradient $C-\sum_{i\in S(z)}x_i(\nu)$, where $x_i(\nu)\in\argmax_{x_i\ge0}\{\pi_i(x_i)-\nu x_i\}$. The resulting multiplier determines all cut coefficients through independent product evaluations. 
%, avoiding the additional solves for $S\cup\{i\}$, $i\notin S$, needed for the marginal coefficients in~\eqref{eq:cutNW}. 
%This scalar search avoids enumerating the guaranteed-shortage configurations characterized by \citet{Chernonog2018}, whose extreme-point result concerns interior quantities in the linear shortage segments. 
%We solve this problem by standard bisection for simplicity although 
The structure studied in~\cite{Chernonog2018} could reduce %this
\ngg{the bisection} to a search over $O(n)$ breakpoints in the case of some bounded demand distributions (e.g., with uniformly distributed demands but not in the case of the distribution-free model), thereby providing a strongly polynomial procedure. 
%Following \citet{ChernonogGoldberg2018}, at most
%; for uniform demand the last step is a linear equation, so $\nu_S$
%is computed exactly in strongly polynomial time, while for triangular demand
%it is a monotone one-dimensional root free of breakpoints. 
Implementation and stopping tolerances are described in Section~\ref{sec:compruntimeexp}.}

\section{Newsvendor \ngg{Demand} Models}
\subsection{Uniform Distribution}

For each $i\in N$, considering a uniform distribution on $[a_i,b_i]$
\begin{align}
\pi_i(x_i)&=\begin{cases}
(p_i-c_i)x_i & x_i \leq a_i\\
(p_i-c_i)x_i+(s_i-p_i)\frac{(x_i-a_i)^2}{2(b_i-a_i)}
%(p_i-c_i)x_i-(p_i-s_i)\left[\frac{x_i^2-a_i^2}{2(b_i-a_i)}-\frac{a_i(x_i-a_i)}{b_i-a_i}\right] + (c_i-p_i)\frac{a_i+b_i}{2} 
& \ngg{x_i\in (a_i,b_i]}.%\text{otherwise.}
%(p_i-c_i)x_i-(p_i-s_i)\frac{[(x_i-a_i)]^2}{2(b_i-a_i)}+ (c_i-2p_i)\frac{a_i+b_i}{2}
\label{UNIFORMPROFIT}
\end{cases}
\end{align}
%\[
%\]
%Note that the constant in the profit function $\pi$ cannot be ignored in our optimization objective function. 
%In the following for $i\in N$, let $v_i\equiv (c_i-p_i)E[D_i]$ denote the constant and in particular for the current case with uniformly distributed demand $v_i=o_i\frac{a_i+b_i}{2}$.  
In order to express $\pi_i$ explicitly and not piecewise we use the %auxiliary %semi-continuous 
%variable $\bar x_i$ %\in \{0\},(a_i,\infty)\}$,
auxiliary variables $\bar x_i\in[0,a_i]$,  $\widehat x_i \in [0,b_i-a_i]$ in place of each original variable $x_i$, for each $i\in N$. Substituting in~
\eqref{UNIFORMPROFIT} we get
%to define
\[
\bar \pi_i(\bar x_i,\widehat x_i)=(p_i-c_i)(\bar x_i+\widehat x_i)+\frac{s_i-p_i}{2(b_i-a_i)}\widehat x_i^2  .
\] Note that for $0\leq x_i \leq a_i$,  
$\pi_i(x_i)=
%\begin{cases}
\bar \pi_i(x_i,0)$,  %& 0\leq x_i \leq a_i\\
and for $x_i > a_i$, $\pi_i(x_i)= \bar \pi_i(a_i, x_i-a_i)$. 
%& x_i > a_i\end{cases}$
Here $\bar x_i$ is the ``guaranteed'' order quantity up to $a_i$, in line with the terminology introduced by~\cite{Chernonog2018}, and $\widehat x_i$ is the order quantity in excess of $a_i$, which is subject to the uncertain demand.  It can now be incorporated in a big-M formulation that models the uniform demand distribution, %and also alleviates the need to use the constant $M$ in formulation~\eqref{MULTPRODNAIVE}.
\begin{subequations}
\label{UNIFORMFORM}
\begin{align}
& \max_{\bar x,\widehat x\in\real^n_+,~z} && \sum_{i\in N} \bar\pi_i(\bar x_i,\widehat x_i)\label{UNIFORMFORMOBJ}\\
& \text{s.t. } && \sum_{i\in N} (\bar x_i+\widehat x_i)\leq C\label{UNIFORMFORM.CCONS}\\
%& && \bar x_i^2\leq u_i && i \in N \label{cons:unifbigm}\\
&  && \widehat x_i \leq (x^U_i-a_i) z_i && i\in N \label{UNIFORMFORM.BIGMCONS0}\\
&  && \bar x_i \leq a_i z_i && i\in N \label{UNIFORMFORM.BIGMCONS1}\\
& && \sum_{i\in N}k_iz_i \leq  K\label{UNIFORMFORM.DISPCONS}\\
& && z\in\{0,1\}^n.\label{UNIFORMFORM.INTEGCONS}
\end{align}
\end{subequations}
\ngg{Here, big-M constants $M_i=a_i$ are applied to variables $\bar x_i$ in~\eqref{UNIFORMFORM.BIGMCONS1}, while}
the big-M constants $x_i^U-a_i$ used for variables $\widehat x_i$ \ngg{in~\eqref{UNIFORMFORM.BIGMCONS0}}, for $i\in N$, follow from Proposition~\ref{prop:xbound} implying that for optimal $(\bar x^*,\widehat x^*,\ngg{z^*})$, we must have $\bar x^*+\widehat x^* \leq x^U$. 
We propose an even stronger formulation that utilizes the conic perspective relaxation technique~\citep{Gunluk10}. In this formulation it will be convenient to rewrite~\eqref{UNIFORMFORM} to have a linear objective function, so using auxiliary variables $\widehat u_i\geq  \ngg{\widehat x_i}^2$, for $i\in N$,  define
\[
\widehat \pi_i(\bar x_i,\widehat x_i,\widehat u_i)=(p_i-c_i)(\bar x_i+\widehat x_i)+\frac{s_i-p_i}{2(b_i-a_i)}\widehat u_i.
\]
The perspective reformulation is the same as formulation~\eqref{UNIFORMFORM} except that it replaces the objective function~\eqref{UNIFORMFORMOBJ} with $\sum_{i\in N}\hat \pi_i(\bar x_i,\widehat x_i,\widehat u_i)$ having the additional auxiliary variable vector $\widehat u\in\real^{n}_+$, and it appends the following constraints to the big-M formulation
\begin{align}
&  \widehat x_i^2 \leq  \widehat u_{i} z_i  &&
% \bar u_{2i}^2 \leq  u_{4i} z_i &&
% \bar u_{3i}^2 \leq  u_{6i} z_i && 
i\in N\label{HYPERBOLEA}.  
\end{align} %These constraints effectively replace their weaker counterparts in the definition of the set $U$.
%???
Note that despite the form of these bilinear constraints they amount to convex rotated second-order cone constraints; see Appendix~\ref{REFORMSEC}. 
The optimization problem~\eqref{UNIFORMFORM}\ngg{, augmented with the additional constraints~\eqref{HYPERBOLEA}, strictly speaking} is a nonconvex MINLP (a MINLP whose continuous relaxation 
\tgg{has either a nonconvex objective or one or more nonconvex constraints})
%is 
%nonconvex
%\ngg{defined either has a nonconvex objective or one or more nonconvex constraints}
but it can be reformulated as a convex (integer) optimization problem. This is described in Appendix~\ref{REFORMSEC}. The resulting perspective formulation is
\begin{equation}
\max_{\ngg{\bar x},\bar x,\hat u\in\real^n_+,~z}\set{\sum_{i\in N}\hat\pi_i(\bar x_i,\widehat x_i,\widehat u_i)}{\eqref{UNIFORMFORM.CCONS}-\eqref{UNIFORMFORM.INTEGCONS},\eqref{HYPERBOLEA}}.\label{UNIFORMFORM.PERSPECTIVE}
\end{equation}
We next consider the triangular distribution in the following section.

\subsection{Triangular Distribution}

We now consider the case of the triangular distribution with each product $i$ having support $[a_i,b_i]$ and \ngg{mode} $m_i$. Then,~\eqref{PROFITEQ} takes the form
\begin{equation}
\pi_i(x_i)=\begin{cases}
(p_i-c_i)x_i & 0\leq x_i \leq a_i\\
(p_i-c_i)x_i+(s_i-p_i)\int_{a_i}^{ x_i}\frac{(t-a_i)^2}{(b_i-a_i)(m_i-a_i)}dt & a_i < x_i \leq m_i\\
(p_i-c_i)x_i+(s_i-p_i)\left(%\int_{a_i}^{ m_i}
\frac{(m_i-a_i)^2}{3(b_i-a_i)}+\int_{m_i}^{x_i}\left(1-\frac{(b_i-t)^2}{(b_i-a_i)(b_i-m_i)}\right)dt\right) & m_i < x_i \ngg{\leq b_i}.
\end{cases}\label{eq:triangorig}
\end{equation}
\noindent In order to express the profit function $\pi_i$ explicitly for each $i\in N$, and not piecewise, so that problem~%\eqref{NAIVECONSLAST}
\ngg{\eqref{MULTPRODNAIVE}}
%can be reformulated as a mathematical program with a continuously differentiable objective function in this case
\tgg{can be written with a single (non-piecewise) objective function in this case}, we use auxiliary variables $\bar x_i\in[0,a_i]$,  $\widehat x_i \in [0,m_i-a_i]$ and $\tilde x_i \in [0,b_i-m_i]$ to write $x_i$ as the sum of these three variables and define the profit function in these variables,  $\bar \pi_i$, as
%\[
%\pi_i(x_i,\bar x_i,\widehat x_i)=(p_i-c_i)x_i-(p_i-s_i)\left(\int_{a_i}^{\bar x_i}\frac{2(\bar x_i-t)(t-a_i)}{(b_i-a_i)(m_i-a_i)}dt+\int_{m_i}^{\widehat x_i}\frac{2(\widehat x_i-t)(b_i-t)}{(b_i-a_i)(b_i-m_i)}dt\right).
%\]
\begin{align}
\bar \pi_i(\bar x_i, \widehat x_i, \tilde x_i) = &(p_i-c_i)(\bar x_i + \widehat x_i + \tilde x_i) + \frac{(s_i-p_i)(m_i-a_i)}{b_i-a_i}\tilde x_i   + \frac{s_i-p_i}{b_i-a_i}\tilde x_i^2\nonumber\\ &+\frac{s_i-p_i}{3(b_i-a_i)}\left(\frac{\widehat x^3_i}{m_i-a_i}-\frac{\tilde x^3_i}{b_i-m_i}\right).\label{eq:intermed}
\end{align}
Note that for $i\in N$, the $\tilde x_i^2$ coefficients, $\frac{s_i-p_i}{b_i-a_i}$, are negative. \ngg{Although this objective is concave over the feasible region it is not globally concave. This implies that  %is the cubic nonconvex of the profit function and 
a nonconvex mathematical program can be written using the profit function in this form, similar to the benchmark model solved using the CONOPT solver in~\cite{Chernonog2018}. In the following we reformulate the problem as a convex conic optimization problem, which enables the solution of the resulting optimization problem using mixed-integer programming solver\tgg{s}. In Appendix~\ref{app:triangularcomp} we show a comparison of solving the problem with the globally nonconcave profit function~\eqref{eq:intermed} using 
%an advanced general
\tgg{the general-purpose} MINLP solver SCIP versus the conic optimization approach.}

%So
\ngg{Proceeding along this line}, in order to reformulate the problem as a conic optimization problem, we first make the variable substitution for each $i\in N$, $\tilde x_i=b_i-m_i-y_i$. So,
\begin{align*}
\hat \pi_i(\bar x_i, \widehat x_i, y_i) =& \bar\pi(\bar x_i, \widehat x_i, b_i-m_i-y_i)\\
 = &(p_i-c_i)(\bar x_i + \widehat x_i + b_i-m_i) - (s_i-c_i)y_i   +\frac{s_i-p_i}{3(b_i-a_i)}\left(\frac{y_i^3}{b_i-m_i}+\frac{\widehat x^3_i}{m_i-a_i}\right)\\
 & - \frac{(s_i-p_i)(b_i-m_i)(-2b_i-m_i+3a_i)}{3(b_i-a_i)}.
\end{align*}

Using auxiliary variables $\widehat w_i=\widehat x_i^3$ and $\tilde w_i=y_i^3$, it is rewritten as a linear function
\begin{align*}
\hat \pi_i(\bar x_i, \widehat x_i, y_i, \widehat w_i, \tilde w_i) =& (p_i-c_i)(\bar x_i + \widehat x_i) - (s_i-c_i)y_i +\frac{s_i-p_i}{3(b_i-a_i)}\left(\frac{\tilde w_i}{b_i-m_i}+\frac{\widehat w_i}{m_i-a_i}\right) \\
& + (b_i-m_i)\left[p_i-c_i- \frac{(s_i-p_i)(3a_i-2b_i-m_i)}{3(b_i-a_i)}\right]. 
\end{align*}

\begin{figure}
    \centering
    \includegraphics[width=0.6\linewidth]{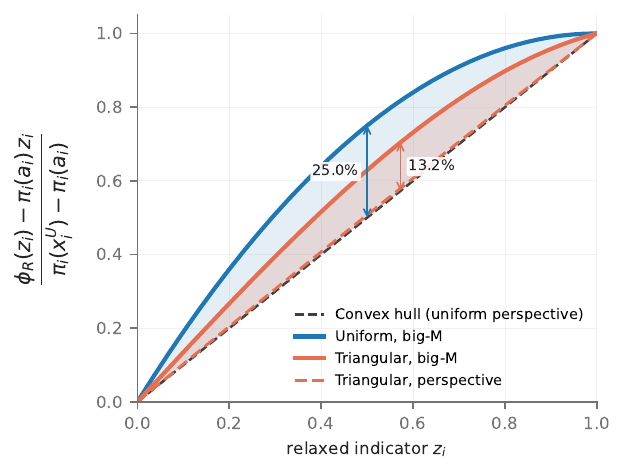}
    \caption{\ngg{Value $\phi_R(z_i)$ of product $i$ in the continuous relaxation as a function of its relaxed indicator $z_i$, for demand on $[a_i, b_i] = [50, 350]$ (triangular mode $m_i = 200$), $p_i = 10$, $c_i = 4$, $s_i = 1$. The ``guaranteed'' linear segment contribution $\pi_i(a_i)z_i$ is subtracted and the result scaled by $\pi_i(x_i^U)-\pi_i(a_i)$, so that the convex hull $z_i\pi_i(x_i^U)$ is the diagonal. 
    %For fixed $z_i$, $\phi_R(z_i)$ is attained at $\bar x_i = a_i z_i$ and $\widehat x_i = (x_i^U-a_i) z_i$.
    \tgg{For uniform demand and fixed $z_i$, $\phi_R(z_i)$ is attained at $\bar x_i = a_i z_i$ and $\hat x_i = (x_i^U-a_i)z_i$; for triangular demand (here $x_i^U > m_i$), $\hat x_i = (m_i-a_i)z_i$ and $b_i-m_i-y_i = (x_i^U-m_i)z_i$.}
    For uniform demand big-M gives $\widehat u_i = ((x_i^U -a_i) z_i)^2$, whereas the perspective is linear in $z_i$,  with $\widehat u_i = (x_i^U-a_i)^2 z_i$.}
    }
    \label{fig:perspectivecomp}
\end{figure}

\tgg{
\ngg{Note that} the above functions %therefore 
describe
successive representations, rather than different economic
objectives. 
%The notation distinguishes successive representations of the
%profit function. 
Specifically, $\pi_i(x_i)$ denotes expected
profit as a function of the physical order quantity. For
triangular demand, 
$\bar{\pi}_i(\bar{x}_i,\widehat{x}_i,\widetilde{x}_i)$ denotes
the cubic expression in the three bounded segment variables,
whose sum determines the order quantity. The notation
$\widehat{\pi}_i$ denotes the expression obtained after
substituting $y_i=b_i-m_i-\widetilde{x}_i$; introducing the
auxiliary cubic variables then makes the objective linear in
the lifted variables. %At the segment decomposition
%corresponding to the physical order quantity and with tight
%lifting constraints, the transformed expressions recover the
%original expected profit. 
} %\noindent For $i=1,\ldots,n$ we 
%\begin{align*}
%\widehat\pi_i(\bar u_i,\widehat u_i, \bar w_i, \widehat w_i, x_i, \bar x_i, \widehat x_i) = &-\frac{p_i-s_i}{3(b_i-a_i)(m_i-a_i)}\bar u_i+\frac{p_i-s_i}{3(b_i-a_i)(b_i-m_i)}\widehat u_i\\
%& +\frac{(p_i-s_i)a_i}{(b_i-a_i)(m_i-a_i)}\bar w_i -\frac{(p_i-s_i)b_i}{(b_i-a_i)(b_i-m_i)} \widehat w_i\\
%& -\frac{(p_i-s_i)a_i^2}{(b_i-a_i)(m_i-a_i)}\bar x_i + \frac{(p_i-s_i)(2b_i-m_i)m_i}{(b_i-a_i)(b_i-m_i)}\widehat x_i\\
%& +(p_i-c_i)(x_i+\bar x_i+\widehat x_i)
%\end{align*}
The resulting big-M conic multiproduct newsvendor MINLP can be formulated as
\begin{subequations}
\label{TRIANGFORM}
\begin{align}
& \max_{\bar x,\widehat x,y,\widehat u,\tilde u,\widehat w,\tilde w\in\real^n_+,~ z} && \sum_{i\in N}\hat \pi_i(\bar x_i, \widehat x_i, y_i, \widehat w_i, \tilde w_i)\\
& \text{s.t.} && \sum_{i\in N}(\bar x_i+\widehat x_i+b_i-m_i-y_i)\leq C\\
& && \widehat x_i^2\leq \widehat u_i  && i\in N\label{TRIANGFORM.BIGM}\\
& && \widehat u_i^2\leq \widehat w_i\widehat x_i && i\in N\label{HYPERBOLEC}\\
& && y_i^2\leq \tilde u_i && i\in N\label{HYPERBOLED}\\
& && \tilde u_i^2\leq \tilde w_iy_i && i\in N\label{HYPERBOLEE}\\
%& && \sum_{i\in N}k_iz_i \leq  K\\
%& && 0 \leq \bar x_i \leq a_iz_i && i \in N\\
& && \widehat x_i \leq (\min\{x^U_i,m_i\}-a_i)\cdot  z_i && i\in N\label{constr:tribigm1}\\
& && b_i-m_i-(x^U_i-m_i)_+ \cdot z_i  \leq y_i %&& i\in N\\
%& &&
\ngg{ \leq b_i-m_i} && \ngg{i\in N}\label{constr:tribigm2}\\
%& && \ngg{\hat u_i \leq (\min\{x^U_i,m_i\}-a_i)^2} && i\in N\\
%& && \widehat w,\tilde w,\widehat u, \tilde u, y\geq 0 \\
& && \eqref{UNIFORMFORM.BIGMCONS1}-\eqref{UNIFORMFORM.INTEGCONS}.
\end{align}
\end{subequations}
\ngg{Note the big-M constants appearing in constraints~\eqref{UNIFORMFORM.BIGMCONS1},~\eqref{constr:tribigm1}, and~\eqref{constr:tribigm2}. In particular, the correctness of the constants in the latter two constraints follows from Proposition~\ref{prop:xbound}}. 
The advantage of conic formulation~\eqref{TRIANGFORM} over one with the original objective function~\eqref{eq:triangorig} and the reformulated objective~\eqref{eq:intermed}, %$\sum_{i\in N}\pi_i(x_i)$
\ngg{as considered by~\cite{Chernonog2018},} 
 is that it is a convex optimization problem with a linear objective function %as well as 
 \ngg{subject to} linear and second-order conic constraints. %whereas
 \ngg{In contrast,} the original objective function \tgg{is defined piecewise and is not twice continuously differentiable.}
 %\ngg{does not generally have a closed form and it is not} %is not 
% twice continuously differentiable. %and
 The objective function~\eqref{eq:intermed} \ngg{being maximized} is continuously differentiable but \ngg{it} is \ngg{(globally)} \ngg{nonconcave}. Hence, formulation~\eqref{TRIANGFORM} has the advantage that it can be solved using standard conic optimization solvers. The \emph{perspective} reformulation of~\eqref{TRIANGFORM} is now obtained by replacing the constraint~\eqref{TRIANGFORM.BIGM} by the bilinear constraint (that can also be reformulated as a second-order cone constraint)~\eqref{HYPERBOLEA}. 
%\begin{align}
%& && \widehat x_i^2\leq \widehat u_iz_i && i\in N\label{constr:triangperpective}.  
%\end{align} 
Note again that despite the apparent form of the bilinear constraints~\eqref{HYPERBOLEC}, \eqref{HYPERBOLEE} as well as~\eqref{HYPERBOLEA}, the variables on the right-hand side are nonnegative so this formulation is in fact a convex SOCP; see Appendix~\ref{REFORMSEC}. 
\ngg{\begin{remark}\label{remark:triang}
Note that in this case the perspective reformulation of the conic formulation~\eqref{TRIANGFORM} replaces and strengthens only one of the constraints, namely ~\eqref{TRIANGFORM.BIGM}, applying to $\widehat x_i$, which represents the physical order quantity $x_i$ over the interval $[a_i,m_i]$. This is in contrast with the uniform distribution where $\widehat x_i$ represents the physical order quantity $x_i$ over the entire support of the demand distribution, given by $[a_i, b_i]$.  
In our experiments of Section~\ref{sec:compruntimeexp} the perspective reformulation offers little, if any, advantage in this case. This is explained by the relatively small interval over which it applies: over this interval the profit function has less of the curvature on which the perspective improvement over the big-M formulation relies; see Figure~\ref{fig:perspectivecomp}.  In accordance with this example, we have also observed that typically the root gap of (big-M) formulation~\eqref{TRIANGFORM} is significantly smaller than that of~\eqref{UNIFORMFORM}. 
\end{remark}}

\subsection{\ngg{Approximating the Normal Demand Distribution}}
\ngg{It has been proposed to approximate normal demand distributions by a uniform distribution in order to model the MPNVP (in the absence of fixed costs) as a quadratic program~\citep{Erlebacher00,AbdelMalek07}. Matching the  normal distribution mean $\mu_i$ and standard deviation $\sigma_i$ by a uniform one results in $a_i=\mu_i-\sqrt{3}\sigma_i$, $b_i=\mu_i+\sqrt{3}\sigma_i$. \cite{AbdelMalek07} report that this approximation empirically is within 1\% of the optimal solution value in their experiments. %(they also evaluate more accurate approximations using Tocher's inverse approximation). 
It is quite intuitive that the triangular distribution matched to have a similar mean $\mu_i$ and standard deviation $\sigma_i$, given by $a_i=\mu_i-\sqrt{6}\sigma_i$, $b_i=\mu_i+\sqrt{6}\sigma_i$ and $m_i=\mu_i$ should improve the approximation of the normal distribution CDF. In particular,~\cite{scherer2003triangular}
report %an analytically derived
the Kolmogorov–Smirnov distance (given by $\sup_{u\in\real} \abs{\Phi(u)-F(u)}$ for CDFs $\Phi,F$) of 0.0164 for the triangular distribution versus 0.0572 for the uniform distribution with respect to the (standard) normal distribution. So, the CDF error is a factor of $3.48$ smaller for the triangular distribution. 

Finally, note that while the normal (as well as truncated-normal) distribution case involves the Gaussian CDF, which does not admit a known second-order cone representation, the Lagrangian cut method of Section~\ref{sec:cuts} applies, since it only requires evaluating $\pi_i^*(\nu)$. 
}

%Finally note that the problem with triangular demand distributions can be modeled as an SOCP~\eqref{TRIANGFORM} (where $k_i=0$ for all $i\in N$) and it can only improve on the approximation of normally distributed demands of the uniform demand distribution.} 

\subsection{Distribution-Free \ngg{and} Mean-Variance Settings}\label{sec:distfree}

The probability distribution of demand is seldom known and may also be difficult to estimate. Using time series sales data to estimate the demand distribution may be challenging since the distribution may change over time, the demand data may be censored when items can be out of stock, and it may be difficult to correctly decompose and remove possible trend and seasonality effects. In place of attempting to estimate the type and entire distribution, distribution-free models only require estimating first and second moment information and optimize based on bounds that are robust to the choice of distribution; for %the 
related \ngg{modern} distributionally robust optimization frameworks, see~\cite{Delage2010,Hanasusanto2015}. 

The distribution-free newsvendor\tgg{, proposed by~\cite{Scarf1957},} \ngg{is often regarded as the first distributionally robust model
%to be considered 
for inventory management%first considered
%\ngg{proposed} by~\cite{Scarf1957}
; for a survey on this subject see~\cite{zhang2025robust}}. It was examined and extended later by \ngg{\cite{ben1976stochastic} and}~\cite{Gallego1993} who also considered a multiproduct distribution-free newsvendor problem. The formulation is based on a bound on the expected shortage, which is established in the following proposition of~\cite{Gallego1993}. 

\begin{proposition}[\cite{Gallego1993}]\label{prop:gallego}
	For $D_i$ distributed with mean $\mu_i$ and variance $\sigma^2_i$,
	\[
	E[(D_i-x_i)_+]\leq \frac{1}{2}(\sqrt{\sigma^2_i+(x_i-\mu_i)^2}-x_i+\mu_i).
	\] Further, there exists a probability distribution for which this holds as an equality. 
\end{proposition}

To relate the expected shortage to profit   function~\eqref{PROFITEQ}, observe that for every demand probability distribution, 
\begin{align*}
\pi_i(x_i) &= (p_i-s_i)\mu_i - (c_i-s_i)x_i-(p_i-s_i)E[(D_i-x_i)_+]\\ &\geq  (p_i-s_i)\mu_i - (c_i-s_i)x_i-\frac{p_i-s_i}{2}\left(\sqrt{\sigma^2_i+(x_i-\mu_i)^2}-x_i+\mu_i\right)\\
& = (p_i-s_i)\mu_i - \theta_i, 
\end{align*} where $\theta_i$ is an upper bound on the expected cost of product $i$ based on Proposition~\ref{prop:gallego}. %A distribution-free model that minimizes $\theta_i$ is also referred to as ``ambiguity averse''; see~\cite{Gallego1993}. 
Hence, the distribution-free model maximizes a lower bound on the expected profit function, or equivalently, minimizes an upper bound on product $i$'s expected cost, $\theta_i$. 

It may also be desirable to combine the ``ambiguity averse'' model with risk aversion; see~\cite{Han2014}. A fundamental and still relevant measure of risk is variance and indeed variance constrained and/or minimization formulations have also been studied~\citep{Wu2009,RubioHerrero2015,Zhang2020,RubioHerrero2020}. \ngg{Let $\Pi_i(x_i)=p_i\min\{D_i, x_i\} + s_i(x_i-D_i)_+-c_ix_i$ denote the random profit, so that $\pi_i(x_i) = E[\Pi_i(x_i)]$. Then,} the variance of the profit for each $i\in N$ is given by
\begin{equation}
V[\Pi_i(x_i)] =(p_i-s_i)^2\left[2x_i
\int_0^{x_i}F_i(t)dt-2\int_0^{x_i}tF_i(t)dt-\left(\int_0^{x_i}F_i(t)dt\right)^2\right].\label{GENVAREQ}
\end{equation}

\tgg{Expression %(13???) 
\eqref{GENVAREQ} depends on the entire distribution $F_i$. %The
\ngg{We now derive a} %following
bound \ngg{on this expression that} depends only on $(\mu_i,\sigma_i)$, as does $\theta_i$. 
%, and grows with the order
%quantity.
\ngg{The bound established in the following proposition will then be used to upper bound the MPNVP portfolio variance.}

\begin{proposition}\label{lem:cv}
Let $D\ge0$ have mean $\mu>0$ and variance $\sigma^2$. Then
$\Var(\min\{D,x\})\le(\sigma/\mu)^2x^2$ for all $x\ge0$, and the constant
$(\sigma/\mu)^2$ cannot be improved (i.e., for this bound to hold over all demand distributions and order quantities). 
\end{proposition}
\begin{proof}
Let $Y=\min\{D,x\}$. We use that for every random variable $Y$ with finite second
moment and every constant $c\in\mathbb R$,
\[
\Var(Y)=E[(Y-E[Y])^2]\le E[(Y-c)^2]. % \tag{a}
\]
%since $E[(Y-c)^2]=\Var(Y)+(E[Y]-c)^2$.

\paragraph{Case $x\ge\mu$.} Let $c=\mu$. If $D\le x$, then $Y-\mu=D-\mu$. Otherwise, if
$D>x$ then $0\le x-\mu=Y-\mu<D-\mu$. Hence, $|Y-\mu|\le|D-\mu|$ and
\[
\Var(Y)\le E[(Y-\mu)^2]\le E[(D-\mu)^2]=\sigma^2\le\frac{\sigma^2}{\mu^2}x^2 .
\]

\paragraph{Case $x<\mu$.} Let $c=x$. Then, $(Y-x)^2=(\min\{D,x\}-x)^2=((x-D)_+)^2$. If $D<x$ then, since $D\ge0$ and $x/\mu<1$,
$0<x-D \le %x-\tfrac{x}{\mu}D=
\tfrac{x}{\mu}(\mu-D)$. Otherwise, if $D\ge x$ then $((x-D)_+)^2=0 \leq
%Hence $((x-D)_+)^2\le
\tfrac{x^2}{\mu^2}(\mu-D)^2$ for every %outcome
such realization, and
\[
\Var(Y)\le E\big[((x-D)_+)^2\big]\le\frac{x^2}{\mu^2}E[(D-\mu)^2]=\frac{\sigma^2}{\mu^2}x^2 .
\]
To show that this bound is sharp, consider a discrete demand distribution given by $P(D=0)=q$ and $P(D=\mu/(1-q))=1-q$ for $q\in(0,1)$. So, 
$E[D]=\mu$, and let the order quantity $x=\mu/(1-q)$. Then, $Y=D\leq x$, so $\Var(Y)=\sigma^2$. This is while the
bound $\sigma^2/\mu^2 x^2=\sigma^2/(1-q)^2$, where the denominator $(1-q)^2$ tends to $1$ as $q\to0$. %, so no
%constant smaller than $\sigma^2/\mu^2$ is valid for all distributions. 
%It is known that the variance is monotonic in the order quantity~\citep{Chen2000}, in the absence of stockout costs as assumed in the current paper, and it is bounded by the two possible boundary limits,
%\[
%\lim_{x_i\rightarrow 0} V[\pi_i(x_i)]=0  \leq V[\pi_i(x_i)] \leq %\begin{cases}
%\lim_{x_i\rightarrow \infty} V[\pi_i(x_i)]=(p_i-s_i)^2 \sigma_i^2 .%\\
%\] see in~\citep{Wu2009,Zhang2020}.
\end{proof}
See also~\citep{Wu2009,Zhang2020} for a related bound for single product newsvendor where normalization with respect to the mean is not required. Since $V[\Pi_i(x_i)]=(p_i-s_i)^2\Var(\min\{D_i,x_i\})$, for independent demands
Proposition~\ref{lem:cv} yields
\[
V\Big[\sum_{i\in N}\Pi_i(x_i)\Big]\le\sum_{i\in N}(p_i-s_i)^2\frac{\sigma_i^2}{\mu_i^2}x_i^2
=\Var\Big[\sum_{i\in N}(p_i-s_i)\,x_i\frac{D_i}{\mu_i}\Big], %\tag{18$'$}
\]
the Markowitz variance of a portfolio with positions $(p_i-s_i)x_i$ in independent
unit-mean assets $D_i/\mu_i$. %(For correlated demands, Minkowski's inequality gives
%the bound $(\sum_i(p_i-s_i)(\sigma_i/\mu_i)x_i)^2$ instead.)
%We propose a distribution-free mean-variance model that adds $\lambda>0$ times the
%bound (18$'$) to the Gallego--Moon cost bound. 
Each product's cost $\theta_i(x_i)+\lambda(p_i-s_i)^2(\sigma_i/\mu_i)^2x_i^2$ is strictly convex, and $x_i^U$ denotes its unconstrained minimizer.
%, the root of a quartic first-order condition.
}

For a mean-variance tradeoff parameter $\lambda > 0$, the distribution-free problem with multiple products and a product %display
\ngg{fixed-cost} constraint is
\begin{subequations}
	\label{DISTFREEFORM}
	\begin{align}
	& \min_{x,\theta,~z} && \sum_{i\in N}\theta_i + \lambda \sum_{i\in N}(p_i-s_i)^2(\sigma_i\ngg{/\mu_i})^2x_i^2\\
	& \text{s.t.} &&  \ngg{\theta_i(x_i)\equiv}(c_i-s_i)x_i+(p_i-s_i)\frac{\sqrt{\sigma^2_i+(x_i-\mu_i)^2}-x_i+\mu_i}{2}\leq\theta_i & i \in N\label{constr:distfreeboundcons}\\	
%	& && x_i^2\leq u_i & i\in N\label{constr:beforeconic}\\ %\label{constr:DFCONICIND}\\
	& && x_i\leq x_i^Uz_i & i \in N \label{constr:DISTFREEBIGM}\\
& && \eqref{constr:CAPACITY}-\eqref{NAIVECONSLAST}\label{constr:distfreelastconstr}.
%	& && \sum_{i\in N}k_iz_i\leq K\\
%	& && z_i\in\{0,1\} & i\in N.
	\end{align}
\end{subequations}
\ngg{Here with a slight ``abuse of notation'' $\theta_i(\cdot)$ is the function corresponding to the left-hand side of~\eqref{constr:distfreeboundcons} and $\theta_i$ is its upper bounding decision variable on the right-hand side.} In order for~\eqref{DISTFREEFORM} to be recognized as a second-order cone problem, for each $i\in N$ and auxiliary variable $\ngg{\tau_i}$,  we replace~\eqref{constr:distfreeboundcons} by the pair of constraints
\begin{align*}
(c_i-s_i)x_i+(p_i-s_i)\frac{\ngg{\tau_i}-x_i+\mu_i}{2}&\leq\theta_i && i \in N\\
\sqrt{\sigma^2_i+(x_i-\mu_i)^2} &\leq \ngg{\tau_i} && i\in N.
\end{align*}
The equivalence of the formulations~\eqref{DISTFREEFORM} and of~\eqref{DISTFREEFORM} with~\eqref{constr:distfreeboundcons} replaced by the latter two constraints follows from the nonnegativity of $p_i-s_i$ for all $i\in N$. 

Note that a big-M constant of $x_i^U$ is applied for each $i\in N$ in~\eqref{constr:DISTFREEBIGM} even though the objective is not maximization of a sum of profit functions of the form~\eqref{PROFITEQ} as considered in Proposition~\ref{prop:xbound}. Since here the objective is to minimize a sum of (separable) convex functions the result of the proposition extends to this case as well.    
%Constraint (13c) can be rewritten as
%\begin{align*}
%\frac{p_i-s_i}{2}(\sigma_i^2+(x_i-\mu_i)^2) & \leq t_i^2\\
%t &= \theta_i-(c_i-s_i)x_i+\frac{1}{2}(p_i-s_i)(x_i-\mu_i)\geq 0
%\end{align*}
The perspective conic reformulation of~\eqref{DISTFREEFORM}, similar to the reformulation applied in the case of uniformly distributed demands, is
\begin{equation}\label{DISTFREECONICFORM}
\min_{x,u,\theta\in\real^n_+,~z}\set{\sum_{i\in N}\theta_i + \lambda \sum_{i\in N}(p_i-s_i)^2 \tgg{(\sigma_i/\mu_i)^2}u_i}{\eqref{constr:distfreeboundcons}-\eqref{constr:distfreelastconstr},\; x_i^2\leq u_iz_i, \; i\in N}.
\end{equation}%replaces $x_i^2$ in the objective with $u_i\geq 0$ and  %the constraint~\eqref{constr:DFCONICIND} is relaxed.
%appends for all $i\in N$ a constraint
%\[
%x_i^2\leq u_iz_i.
%\] %replaced with
%$x_i\leq M_iz_i$ where $M_i=x^U_i$. 
\tgg{\medskip
\noindent\textbf{A data-dependent range for the penalty parameter.}
\ngg{A simple lower bound is zero\tgg{,} in which case we obtain the distribution-free model of~\cite{Scarf1957}.} We define a data-dependent upper %endpoint
\ngg{bound} for the penalty-parameter.
%sensitivity analysis using a negligible-order criterion. 
Let
$\varepsilon>0$ denote \ngg{some small} %product-specific 
order quantity %regarded as negligible
\ngg{%. Then, defining
\tgg{ and define} the marginal cost of a product, associated with optimality conditions of  model~\eqref{DISTFREEFORM} when both~\eqref{constr:CAPACITY} and \eqref{constr:PRODUCTYPE} are nonbinding, %$mc_i(x_i)=\partial \theta_i/\partial x_i (x_i)+2\lambda(p_i-s_i)^2\sigma_i^2x$
 \tgg{$mc_i(x_i)=\partial\theta_i/\partial x_i(x_i)+2\lambda(p_i-s_i)^2(\sigma_i/\mu_i)^2x_i$}.
It follows from convexity that $mc_i(x_i)\geq mc_i(\varepsilon)$ for all $x_i\geq \varepsilon$, implying a penalty range upper bound}, %We set
%\[
%\lambda_{\max}
%=
%\max_{i\in N:\sigma_i>0}
%\left[
%\displaystyle
%\frac{p_i-s_i}{2}
%\left(
%1+\frac{\mu_i-\varepsilon}
%{\sqrt{\sigma_i^2+(\varepsilon-\mu_i)^2}}
%\right)
%5-(c_i-s_i)
%\right]_+
%(2(p_i-s_i)^2\sigma_i^2\varepsilon)^{-1}.
%\]\
\tgg{\[
\lambda_{\max}=\max_{i\in N:\,\sigma_i>0}\Big[\frac{p_i-s_i}{2}\Big(1+\frac{\mu_i-\varepsilon}{\sqrt{\sigma_i^2+(\varepsilon-\mu_i)^2}}\Big)-(c_i-s_i)\Big]_+\frac{\mu_i^2}{2(p_i-s_i)^2\sigma_i^2\,\varepsilon}.
\] 
%Because the weights $(\sigma_i/\mu_i)^2$ are dimensionless, $\lambda$ and
%$\lambda_{\max}$ do not depend on the unit of demand (with prices per unit).
} \ngg{It is an upper bound in the sense that penalty parameter values $\lambda\geq \lambda_{\max}$ yield negligible order solution vectors $x^*$ with $x^*_i\leq \varepsilon$ \ngg{for all $i\in N$ with $\sigma_i>0$}. Finally, \tgg{if $\sigma_i > 0$ for all $i \in N$, it suffices to set $\varepsilon < C/n$: then, for $\lambda \geq  \lambda_{\max}, \sum_{i\in N} x_i^* \leq n\varepsilon < C$, so constraint ~\eqref{constr:CAPACITY} is not binding.} %note that in fact it suffices to set $\varepsilon < C/n$. Then, for $\lambda\geq\lambda_{\max}$, $mc_i(C/n) > 0$ for all $i\in N$ and constraint~\eqref{constr:CAPACITY} cannot be a binding constraint;  if~\eqref{constr:CAPACITY} is binding then we must have for all $i\in N$ with $0<x_i<x_i^U$ that $mc_i(x_i)=-\nu \leq  0$, where $\nu$ is the Lagrange multiplier associated with constraint~\eqref{constr:CAPACITY}, while $mc_i(x_i)\geq mc_i(C/n) > 0$, thereby establishing a contradiction.
}
} 
%The numerator is the positive part of the
%derivative of the unregularized profit lower bound at $\varepsilon_i$,
%while the denominator represents the marginal quadratic penalty per
%unit of $\lambda$ at that quantity. For any $\lambda\geq\lambda_{\max}$,
%the derivative of the regularized single-product cost is nonnegative
%at $x_i=\varepsilon_i$. Strict convexity therefore guarantees
%$x_i^U(\lambda)\leq\varepsilon_i$ for every product with positive
%demand variance. Products with zero demand variance are excluded
%because their quadratic-penalty weight vanishes. Thus,
%$\lambda_{\max}$ provides an interpretable strong-regularization
%endpoint for sensitivity analysis, rather than a theoretical upper
%limit on admissible values of $\lambda$.}

\section{Experiments}\label{sec:exp}

In this section we present both computational running time experiments and predictive performance experiments. The computational running time experiments  evaluate the perspective reformulations~\ngg{\eqref{UNIFORMFORM.PERSPECTIVE}, \eqref{TRIANGFORM} with~\eqref{TRIANGFORM.BIGM} replaced by~\eqref{HYPERBOLEA}, and \eqref{DISTFREECONICFORM},} compared with the corresponding big-M formulations~\ngg{\eqref{UNIFORMFORM}, \eqref{TRIANGFORM}, and~\eqref{DISTFREEFORM}, respectively}. \ngg{All models are evaluated against the Lagrangian %dual %submodular
cut method. Finally,} the predictive performance experiments aim to compare the efficacy of the different models vs. a standard data-driven model using real sales data. 

\subsection{Computational Running Time Experiments}\label{sec:compruntimeexp}

First, the running time of \ngg{the perspective formulations~\ngg{\eqref{UNIFORMFORM.PERSPECTIVE}, \eqref{TRIANGFORM} with~\eqref{TRIANGFORM.BIGM} replaced by~\eqref{HYPERBOLEA}, and \eqref{DISTFREECONICFORM}}}
%~\eqref{UNIFORMFORM} and~\eqref{TRIANGFORM} 
are  compared with the corresponding big-M formulations~\ngg{\eqref{UNIFORMFORM}, \eqref{TRIANGFORM},~\eqref{DISTFREEFORM}, and with the Lagrangian cut method given by formulation~\eqref{form:cpm}}. These  experiments were run using the %Julia/JuMP 
\ngg{Python/CVXPY} interface of the state-of-the-art %CPLEX
\ngg{Gurobi} solver, version %22.1.1
\ngg{13.0.2}. \ngg{For the experiment of Appendix~\ref{app:triangularcomp} we used SCIP version 10.0.3.} The experiments were run on a %personal computer with a 6 core, 12 MB cache, 3.2 GHz CPU and 
%32 GB of RAM. 
\ngg{Windows server with two Xeon Silver 4110 CPUs and 256 GB of RAM}. \ngg{In all experiments of the current section Gurobi is run with one thread, a one-hour time limit, and a relative MIP gap of $0.05\%$.} 
%Similarly the computational running times and branch-and-bound nodes of data-driven formulation~\eqref{DATAFORM} will be compared with the corresponding big-M formulation~\eqref{DATAFORMNAIVE}.

\ngg{\paragraph{Gurobi modeling considerations and our implementation.} In our Gurobi implementation of the models, in the uniform formulation~\eqref{UNIFORMFORM}, \(\widehat x_i^2\) in the objective is replaced by \tgg{ the }%an 
auxiliary \(u_i\) in a linear objective. (It imposes \(\widehat x_i^2\leq u_i\) for big-M and \(\widehat x_i^2\leq u_i z_i\) for the perspective model, using rotated second-order cones.) This reformulation appears to enhance the performance of Gurobi in solving the model perhaps due to enhancing its ability to identify and exploit the separability in the objective variables corresponding to different products $i\in N$. For the triangular formulation~\eqref{TRIANGFORM}, 
to address the large values created by the cubic auxiliary variables, our implementation scales each product’s cone variables: if \(\widehat x_i=H_i\widehat x_i^{\,s}\), it represents the associated square and cube variables as \(H_i^2u_i^{s}\) and \(H_i^3w_i^{s}\), with analogous scaling for \(y_i\). The cones are imposed on the scaled variables, which helped to address some of Gurobi's numerical errors resulting from poor cone conditioning.  
}

\ngg{\paragraph{ \tgg{Lagrangian} %Dual-
cut implementation.} Cuts~\eqref{eq:dualcut} are generated through a lazy-constraint callback at integer candidates. %Product responses are evaluated in closed form for uniform and triangular demand, with marginal ties handled during allocation recovery. 
The scalar problem~\eqref{eq:dualrep} is solved by bisection search on $[0,\nu_{\max}]$, where $\nu_{\max}(z)=\max_{i\in N:z_i=1}\partial\pi_i/\partial x_i(0)$, stopping when the  bracket width is below $10^{-14}\max\{1,\nu_{\max}(z)\}$ %(or a given number of iterations that is not reached in our experiments
%or after 100
(safeguarded by a maximum number of iterations that is never reached in our experiments). %, where $\nu_{\max}(z)=\max_{i\in N:z_i=1}\partial\pi_i/\partial x_i(0)$. %
%(or a given maximum number of iterations). 
A cut is added when the candidate objective exceeds the %recovered
lower bound (feasible) profit $L=\phi(z)$ by more than $10^{-6}+10^{-9}\max\{1,|L|\}$. 
%As in inexact decomposition methods~\citep{Guigues2020}, the optimality statement requires valid cuts and accurate separation. Let $\pi(x^\star)$ denote the optimal objective value, $U$ the master's global upper bound, and $\hat y$ its incumbent objective. Termination at relative MIP gap $g$, together with $\hat y\le L+\tau$, yields
%\begin{equation}\label{eq:dualcutgap}
%  0\le \pi(x^\star)-L\le U-L\le g|\hat y|+\tau.
%\end{equation}
It should also be noted that %in
our Lagrangian cut method %implementation
for the distribution-free formulation~\eqref{DISTFREEFORM} is applied to the equivalent maximization objective, replacing each $\theta_i$ term in the objective by \(\theta_i(0)-\theta_i\) for each $i\in N$ instead: it also involves a constant offset. Its relative gap is consequently measured on a different objective scale than the corresponding big-M and perspective formulations.}

\paragraph{Generating the Input Data.} The problem input data includes both demand distribution parameters and other cost-related input data. Cost-related input data is generated using the following  distribution parameters, similar to~\cite{Chernonog2018}, for the inventory data, 
\begin{itemize}
	\item For $i\in N$, the demand distribution parameters are generated as $a_i\sim U[0,100]$ and $b_i-a_i\sim U[100,500]$, for uniformly distributed demands. For triangular distributed demand, $a$ and $b$ are generated similarly and following that $m_i\sim U[a_i,b_i]$. For the distribution-free model, for $i\in N$, $\mu_i\sim U[100,500]$, \ngg{$\sigma_i\sim U[\mu_i/6,\mu_i/2]$}, and here $\lambda=\ngg{10^{-4}}$.
	\item For $i\in N$, the cost parameters $c_i\sim U[0,10]$, then the prices $p_i = c_i(1.1+r_1)$ where $r_1\sim U[0,1.4]$,  $s_i=r_{2,i}c_i$ where $r_{2,i}\sim U[-0.9,0.9]$ \ngg{(drawn independently for each $i\in N$)}.
	\item For the budget right-hand side, in these experiments, $C=r_3\sum_{i\in N}x^U_i$ where $r_3\sim U[1/5,1/3]$.
	%$\item %The knapsack constraint right-hand side $K$ is generated uniformly at random from $[\min (10,\lceil n/5\rceil]), \ldots, 100n]$. Each display costs $k_i$ is generated as an integer from $[1,K]$  so that it is correlated with an estimate of the potential profit of product $i\in N$. 
	\end{itemize}
	Finally, similar to a correlated random knapsack instance generation scheme in~\cite{PISINGER2004}, for $i\in N$, we generate $k_i$ to be correlated with the expected item profit, which is commonly used to generate knapsack instances that are difficult to solve in practice. %In our case, 
    In particular, such profits are estimated by $\tilde\pi_i\ngg{=\pi_i(x^U_i)}$. %depending on the demand distribution. 
	%which is the optimal profit  of product $i\in N$, in the relaxation solution of~\eqref{MULTPRODNAIVE}, which relaxes both the product-type constraint~\eqref{constr:PRODUCTYPE} and capacity constraint~\eqref{constr:CAPACITY}. 
	Once it is estimated then for each $i\in N$, \ngg{we set for some small $\epsilon>0$}, 
	\begin{equation}
	\label{eq:kidefn}
	k_i= \tilde\pi_i+ \epsilon. %\max_{l\in N}\tilde \pi_l/10.
	\end{equation} \ngg{(In the experiments of Tables~\ref{table:uniform_compute}--\ref{tab:strongly-correlated-distribution-free-005}, $\epsilon=10^{-9}$.)}
	Then, for some $\kappa\in\{1,\ldots,101\}$,  $K=\sum_{i\in N}k_i\frac{\kappa}{101}$. In particular, in our running time experiments $\kappa=50$ which appeared more likely to generate computationally challenging instances. \ngg{The generated instances and code are available at \cite{Chernonog2026}.} %\rceil-\lfloor \lceil \tilde\pi_i+K/10\rceil /K \rfloor K $. %In particular, the maximum profit of the unconstrained newsvendor problem:
\begin{table}[]
\centering
\caption{Computational running-time results for %strongly correlated 
uniform-demand instances. Results are averages over 30 runs. % using Gurobi with one thread, a one-hour time limit per method, and a relative MIP gap of $0.05\%$. 
\ngg{Here ``avg.'' refers to average and ``inc. lim.'' refers to including the runs reaching the time limit.}
%\tgg{Avg.” denotes the average over runs reaching the prescribed optimality tolerance. “Avg. inc. lim.” additionally includes runs terminated at the time limit. For time-limited runs, the recorded solution time and node count at termination are included. “Time Limit” reports the number of runs terminated by the time limit, and “B&B Nodes” denotes branch-and-bound nodes.}
}
\label{table:uniform_compute}
\resizebox{\textwidth}{!}{%
\begin{tabular}{lllrrrrrrr}
\toprule
Formulation/  & &  & \multicolumn{7}{c}{$n$}\\
\cmidrule{4-10}
%\toprule
Method & Measure & Statistic &  \multicolumn{1}{c}{$100$} & \multicolumn{1}{c}{$200$} & \multicolumn{1}{c}{$300$} & \multicolumn{1}{c}{$400$} & \multicolumn{1}{c}{$500$} & \multicolumn{1}{c}{$600$} & \multicolumn{1}{c}{$700$} \\
%Formulation & Measure & Statistic & $n=100$ & $n=200$ & $n=300$ & $n=400$ & $n=500$ & $n=600$ & $n=700$ \\
\midrule
\multirow{5}{*}{Big-M}
 & \multirow{2}{*}{Time (s)} & Avg.          & 2.634E+1 & 4.369E+1 & 9.444E+1 & 9.016E+1 & 2.393E+2 & 3.212E+2 & 1.491E+2 \\
 &                          & Avg. inc. lim.& 7.411E+2 & 1.229E+3 & 1.146E+3 & 1.260E+3 & 1.584E+3 & 2.070E+3 & 2.220E+3 \\
 & \multirow{2}{*}{B\&B Nodes} & Avg.       & 1.003E+4 & 6.111E+3 & 1.038E+4 & 6.828E+3 & 1.584E+4 & 1.862E+4 & 7.250E+3 \\
 &                          & Avg. inc. lim.& 2.632E+5 & 3.083E+5 & 1.988E+5 & 1.519E+5 & 1.325E+5 & 1.427E+5 & 1.251E+5 \\
 & Time Limit               & Number         & 6 & 10 & 9 & 10 & 12 & 16 & 18 \\
\midrule
\multirow{5}{*}{Perspective}
 & \multirow{2}{*}{Time (s)} & Avg.          & 1.871E+0 & 1.796E+0 & 2.832E+0 & 3.888E+0 & 8.233E+0 & 6.314E+0 & 7.392E+0 \\
 &                          & Avg. inc. lim.& 1.871E+0 & 1.796E+0 & 2.832E+0 & 3.888E+0 & 8.233E+0 & 6.314E+0 & 7.392E+0 \\
 & \multirow{2}{*}{B\&B Nodes} & Avg.       & 1.949E+2 & 1.729E+2 & 1.779E+2 & 1.745E+2 & 4.054E+2 & 3.034E+2 & 2.590E+2 \\
 &                          & Avg. inc. lim.& 1.949E+2 & 1.729E+2 & 1.779E+2 & 1.745E+2 & 4.054E+2 & 3.034E+2 & 2.590E+2 \\
 & Time Limit               & Number         & 0 & 0 & 0 & 0 & 0 & 0 & 0 \\
\midrule
\multirow{5}{*}{Cuts}
 & \multirow{2}{*}{Time (s)} & Avg.          & 7.200E-2 & 1.550E-1 & 1.390E-1 & 1.380E-1 & 1.800E-1 & 2.190E-1 & 2.030E-1 \\
 &                          & Avg. inc. lim.& 7.200E-2 & 1.550E-1 & 1.390E-1 & 1.380E-1 & 1.800E-1 & 2.190E-1 & 2.030E-1 \\
 & \multirow{2}{*}{B\&B Nodes} & Avg.       & 5.900E+0 & 4.600E+0 & 1.000E+0 & 1.000E+0 & 2.100E+1 & 4.950E+1 & 3.890E+1 \\
 &                          & Avg. inc. lim.& 5.900E+0 & 4.600E+0 & 1.000E+0 & 1.000E+0 & 2.100E+1 & 4.950E+1 & 3.890E+1 \\
 & Time Limit               & Number         & 0 & 0 & 0 & 0 & 0 & 0 & 0 \\
\bottomrule
\end{tabular}%
}
\end{table}

\begin{table}[]
\centering
\caption{Computational running-time results for %strongly correlated 
triangular-demand instances. Results are averages over 30 runs\ngg{. Here ``avg.'' refers to average and ``inc. lim.'' refers to including runs reaching the time limit.}
%\tgg{Avg.” denotes the average over runs reaching the prescribed optimality tolerance. “Avg. inc. lim.” additionally includes runs terminated at the time limit. For time-limited runs, the recorded solution time and node count at termination are included. “Time Limit” reports the number of runs terminated by the time limit, and “B&B Nodes” denotes branch-and-bound nodes.}
}
\label{tab:strongly-correlated-triangular-005}
\resizebox{\textwidth}{!}{%
\begin{tabular}{lllrrrrrrr}
\toprule
Formulation/  & &  & \multicolumn{7}{c}{$n$}\\
\cmidrule{4-10}
%\toprule
Method & Measure & Statistic &  \multicolumn{1}{c}{$100$} & \multicolumn{1}{c}{$200$} & \multicolumn{1}{c}{$300$} & \multicolumn{1}{c}{$400$} & \multicolumn{1}{c}{$500$} & \multicolumn{1}{c}{$600$} & \multicolumn{1}{c}{$700$} \\
%Formulation & Measure & Statistic & $n=100$ & $n=200$ & $n=300$ & $n=400$ & $n=500$ & $n=600$ & $n=700$ \\
\midrule
\multirow{5}{*}{Big-M}
 & \multirow{2}{*}{Time (s)} & Avg.          & 8.983E+0 & 6.968E+0 & 1.129E+1 & 2.625E+1 & 4.137E+1 & 7.617E+1 & 4.773E+1 \\
 &                          & Avg. inc. lim.& 8.983E+0 & 6.968E+0 & 1.129E+1 & 2.625E+1 & 4.137E+1 & 7.617E+1 & 4.773E+1 \\
 & \multirow{2}{*}{B\&B Nodes} & Avg.       & 3.484E+3 & 6.917E+2 & 8.053E+2 & 2.832E+3 & 3.349E+3 & 6.497E+3 & 2.281E+3 \\
 &                          & Avg. inc. lim.& 3.484E+3 & 6.917E+2 & 8.053E+2 & 2.832E+3 & 3.349E+3 & 6.497E+3 & 2.281E+3 \\
 & Time Limit               & Number         & 0 & 0 & 0 & 0 & 0 & 0 & 0 \\
\midrule
\multirow{5}{*}{Perspective}
 & \multirow{2}{*}{Time (s)} & Avg.          & 3.089E+0 & 9.771E+0 & 1.161E+1 & 7.370E+1 & 8.142E+1 & 3.372E+1 & 4.099E+1 \\
 &                          & Avg. inc. lim.& 3.089E+0 & 9.771E+0 & 1.161E+1 & 7.370E+1 & 8.142E+1 & 1.526E+2 & 4.099E+1 \\
 & \multirow{2}{*}{B\&B Nodes} & Avg.       & 7.628E+2 & 2.409E+3 & 1.184E+3 & 1.481E+4 & 1.234E+4 & 2.556E+3 & 2.729E+3 \\
 &                          & Avg. inc. lim.& 7.628E+2 & 2.409E+3 & 1.184E+3 & 1.481E+4 & 1.234E+4 & 2.055E+4 & 2.729E+3 \\
 & Time Limit               & Number         & 0 & 0 & 0 & 0 & 0 & 1 & 0 \\
\midrule
\multirow{5}{*}{Cuts}
 & \multirow{2}{*}{Time (s)} & Avg.          & 9.300E-2 & 1.050E-1 & 1.420E-1 & 1.850E-1 & 2.140E-1 & 2.160E-1 & 2.170E-1 \\
 &                          & Avg. inc. lim.& 9.300E-2 & 1.050E-1 & 1.420E-1 & 1.850E-1 & 2.140E-1 & 2.160E-1 & 2.170E-1 \\
 & \multirow{2}{*}{B\&B Nodes} & Avg.       & 3.230E+1 & 1.000E+0 & 1.000E+0 & 2.160E+1 & 1.000E+0 & 4.600E+0 & 1.350E+1 \\
 &                          & Avg. inc. lim.& 3.230E+1 & 1.000E+0 & 1.000E+0 & 2.160E+1 & 1.000E+0 & 4.600E+0 & 1.350E+1 \\
 & Time Limit               & Number         & 0 & 0 & 0 & 0 & 0 & 0 & 0 \\
\bottomrule
\end{tabular}%
}
\end{table}

\begin{table}[]
\centering
\caption{Computational running-time results for %strongly correlated 
distribution-free instances \ngg{with $\lambda=10^{-4}$. 
Results are averages over 30 runs; no run reached the one-hour time limit.}  
%, using Gurobi with one thread, a one-hour time limit per method, and a relative MIP gap of $0.05\%$.
}
\label{tab:strongly-correlated-distribution-free-005}
\resizebox{\textwidth}{!}{%
\begin{tabular}{llrrrrrrr}
\toprule
Formulation/  & & \multicolumn{7}{c}{$n$}\\
\cmidrule{3-9}
%\toprule
Method & Measure &  \multicolumn{1}{c}{$100$} & \multicolumn{1}{c}{$200$} & \multicolumn{1}{c}{$300$} & \multicolumn{1}{c}{$400$} & \multicolumn{1}{c}{$500$} & \multicolumn{1}{c}{$600$} & \multicolumn{1}{c}{$700$} \\
\midrule
%Time (s)Time (s)Time (s)
 \multirow{2}{*}{Big-M} & Time (s) & 3.325E+1 & 4.396E+0 & 6.983E+0 & 1.537E+1 & 8.776E+0 & 1.666E+1 & 2.098E+1 \\
 & B\&B Nodes    & 3.279E+3 & 2.657E+2 & 3.177E+2 & 6.314E+2 & 3.603E+2 & 6.142E+2 & 6.444E+2 \\
\midrule
\multirow{2}{*}{Perspective}
 & Time (s) & 7.058E+1 & 1.017E+1 & 3.768E+0 & 1.953E+1 & 1.063E+1 & 1.059E+1 & 2.908E+1 \\
 & B\&B Nodes    & 2.848E+2 & 2.004E+2 & 1.432E+2 & 4.854E+2 & 2.406E+2 & 2.864E+2 & 5.039E+2\\
\midrule
\multirow{2}{*}{Cuts}
 & Time (s) & 6.024E-1 & 7.921E-1 & 8.744E-1 & 9.723E-1 & 9.762E-1 & 1.434E+0 & 1.320E+0 \\
 & B\&B Nodes    & 1.000E+1 & 2.800E+0 & 2.733E+0 & 1.000E+0 & 1.000E+0 & 2.327E+1 & 1.180E+1\\
\bottomrule
%\multirow{2}{*}{Big-M} 
 %& \multirow{1}{*}{CPU Seconds}          & 5.655E+0 & 4.778E+0 & 9.213E+0 & 1.429E+1 & 1.244E+1 & 1.951E+1 & 2.958E+1 \\
 %& \multirow{1}{*}{B\&B Nodes}    & 3.739E+2 & 2.566E+2 & 3.243E+2 & 4.804E+2 & 4.004E+2 & 6.065E+2 & 6.471E+2 \\
%\midrule
%\multirow{2}{*}{Perspective}
% & \multirow{1}{*}{CPU Seconds}          & 2.629E+1 & 4.381E+0 & 7.360E+0 & 1.123E+1 & 2.867E+1 & 1.333E+1 & 7.000E+1 \\
% & \multirow{1}{*}{B\&B Nodes}     & 2.646E+2 & 1.390E+2 & 1.933E+2 & 2.831E+2 & 4.435E+2 & 2.591E+2 & 6.574E+2 \\
%\midrule
%\multirow{2}{*}{Cuts}
% & \multirow{1}{*}{CPU Seconds}     & 8.650E-1 & 1.265E+0 & 1.148E+0 & 1.508E+0 & 1.492E+0 & 2.197E+0 & 1.914E+0 \\
% & \multirow{1}{*}{B\&B Nodes}    & 2.630E+1 & 2.970E+1 & 1.000E+0 & 4.900E+0 & 1.000E+0 & 2.890E+1 & 1.540E+1 \\
%\bottomrule
\end{tabular}%
}
\end{table}

 Tables~\ref{table:uniform_compute}--\ref{tab:strongly-correlated-distribution-free-005} compare the running times and number of nodes in solving the perspective reformulations~\ngg{\eqref{UNIFORMFORM.PERSPECTIVE}, \eqref{TRIANGFORM} with~\eqref{TRIANGFORM.BIGM} replaced by~\eqref{HYPERBOLEA}, and \eqref{DISTFREECONICFORM}}, respectively, with running the corresponding big-M formulations. In all of these cases the Gurobi solver MIP gap is set to  0.05\%. %The computed optimality gap in the tables is averaged over the runs reaching the time limit. 
% Examining these results, a computational advantage is most striking in the results of Table~\ref{table:uniform_compute} for uniformly distributed demands, but is \ngg{less} evident for the distribution-free model in Table~\ref{tab:strongly-correlated-distribution-free-005}, and %not as evident in the results 
 %\ngg{but such an advantage is not apparent}
% for the triangular distributed demands in Table~\ref{tab:strongly-correlated-triangular-005}.
 \tgg{These results show that the perspective reformulation yields a substantial computational advantage for uniformly distributed demands (Table ~\ref{table:uniform_compute}), but no consistent improvement over big-M for the distribution-free model (Table ~\ref{tab:strongly-correlated-distribution-free-005}) or for triangular distributed demands (Table ~\ref{tab:strongly-correlated-triangular-005}).}
 %This may be partly explained by the fact that the formulation~\eqref{TRIANGFORM} is different from its big-M counterpart only with respect to one of a few constraints that apply to each product $i\in N$. Nevertheless, it can be observed that for $n=300$ and $n=400$ fewer than half of the instances are solved within the time limit using the big-M formulation while for the conic formulation all instance are solved within the time limit for $n=300$ and 22 out of 30 runs complete within the time limit.
 \ngg{The reason for the lack of \tgg{ a consistent }improvement of the perspective formulation over the big-M (conic) formulation~\eqref{TRIANGFORM} for the triangular distribution is summarized by Remark~\ref{remark:triang}.} \ngg{We have observed smaller root gaps for the triangular distribution in accordance with Remark~\ref{remark:triang}, which explains why the problem becomes easier to solve with triangular demand distributions so that there is less room for improvement. Further, as explained by Remark~\ref{remark:triang}, in the case of the triangular distribution the perspective makes less of a difference as it applies to a smaller range of physical order quantity $x_i\in (a_i,m_i)$.} \ngg{In the distribution-free model experiments in Table~\ref{tab:strongly-correlated-distribution-free-005}, the perspective reformulation reduced the average number of branch-and-bound nodes, but in most cases it did not reduce the average running time (most likely because of the increased per-node compute times involved in solving the nonlinearly constrained model~\eqref{DISTFREECONICFORM}). The Lagrangian cut method however shows a significant improvement in all of our experiments with all instances being solved in under 1.5 seconds on average with only a few B\&B nodes, compared with hundreds to %tens
 \tgg{hundreds} of thousands of nodes 
 %all instances being solved within 2-3 seconds and only a few B\&B nodes 
% compared to thousands for nodes 
when solved using Gurobi (whether solving the big-M or perspective formulation).}

\subsection{Predictive Performance Using Empirical Sales Data}

We now compare the predictive performance of the distribution-based formulations~\eqref{UNIFORMFORM} and~\eqref{TRIANGFORM} with the distribution-free model~\eqref{DISTFREEFORM}. When using empirical data, solving the distribution-based models requires the estimation of each product's demand distribution parameters while the distribution-free model requires only first and second moment information to be estimated. 
%Given demand time series data over time periods $t$, the order quantities $x^*_i$ can be determined for each $i\in N$, and the ordering policies corresponding to each of the optimization models~\eqref{UNIFORMFORM} and~\eqref{TRIANGFORM} can be evaluated.

\paragraph{A benchmark model -- the data-driven approach.} In contrast, we also compare to a data-driven model that directly solves for the empirical demands observed within the training data window, and that is based on a sample average approximation or an empirical risk minimization approach; see~\cite{Shapiro2013,Bertsimas2005,Bertsimas2006,Beutel2012,Levi2015,Bertsimas2020,Punia2020} and references therein. %\tgg{Recent feature-based approaches go beyond this benchmark by integrating richer information directly into the replenishment decision. For example, ~\cite{yang2023data} use high-dimensional and mixed-frequency covariates together with variable-selection and regularization methods. The empirical formulation used here has a more limited purpose: it provides a transparent sample-average benchmark based on the observed demand realizations and does not attempt to learn a feature-dependent ordering policy.} 
\tgg{We incorporate product-selection decisions into the empirical \ngg{data-driven}
newsvendor benchmark  \ngg{model} by introducing binary selection variables
and imposing the linking, inventory-capacity, and
product-introduction budget constraints~\eqref{constr:BIGM}--\eqref{NAIVECONSLAST}.  
Together with the empirical underage and overage cost terms, 
%these constraints yield the mixed-integer linear programming
%formulation (23).
} %It can be extended to incorporate display space constraints in a straightforward manner similar to the formulations~\eqref{UNIFORMFORM},~\eqref{TRIANGFORM}, and~\eqref{DISTFREEFORM}, except that since it is a linear formulation it cannot benefit from the strengthening thanks to the perspective reformulation.
the resulting formulation %with big-M indicator variables and a fixed-cost constraint 
is
\begin{subequations}
	\label{DATADRIVENFORM}
\begin{align}
& \min_{\ngg{u,o\in\real_+^{n\times |T_{\text{train}}|}}} && \sum_{t\in T_{\text{train}}}\sum_{i\in N}(p_i-c_i)u_{it} + \sum_{t\in T_{\text{train}}}\sum_{i\in N}(c_i-s_i)o_{it} \\
& \text{s.t.} && u_{it} \geq  D_{it}-x_i && i\in N, t\in T_{\text{train}}\\
& && o_{it} \geq x_i- D_{it} && i\in N, t\in T_{\text{train}}\\
& && \eqref{constr:BIGM}-\eqref{NAIVECONSLAST}.
\end{align}
\end{subequations}
Note that this formulation is similar to a data-driven mixed-integer programming formulation in~\cite{Bertsimas2005}, except that rather than the fixed costs appearing in the objective function they are constrained by the %display capacity 
\ngg{fixed-cost budget} constraint. For each $i\in N$ it suffices here to choose $M_i=\max_{t\in T_{\text{train}}}D_{it}$. 

% and~\eqref{DATAFORM}.
\paragraph{Experiment design.} In our experiment we consider the Online \ngg{Retail}~\citep{Chen2012} time-series sales dataset and process the transaction data into weekly sales data. In total there are 55 weeks of sales data. For each product stock keeping unit (SKU) code we selected the most frequent price (in our weekly data), and we maintained in the data only products sold on a fairly regular basis so those having transactions in at least 36 out of the 55 weeks. In total 969 products (SKUs) remain out of the original 3,923 products.
 Finally, as described for the data-driven method all of the experiments in this section are based on a partitioning into several training $T_{\text{train}}$ and subsequent test sets $T_{\text{test}}$ based on a rolling window scheme. Specifically, in our experiments we find it convenient that each test set is a singleton (i.e., $\card{T_{\text{test}}}=1$). For each one of the following schemes defining the training set $T_{\text{train}}$, we start testing on period $\card{T_{\text{train}}}+1$ :
 \begin{itemize}
 	\item  An incrementally increasing scheme, where the first training set has initially $\card{T_{\text{train}}}=10$ but for each subsequent period it increases in size up to the last training set in which $\card{T_{\text{train}}}=54$.
 	\item A scheme in which  $\card{T_{\text{train}}}=20$ is fixed throughout, that is using only the prior 20 weeks of data.
 	\item A scheme in which  $\card{T_{\text{train}}}=10$ is fixed throughout, that is using only the prior 10 weeks of data.
 	\end{itemize}
 For each of the distribution-based methods the %distribution parameters are estimated according %to the maximum likelihood method, so 
\ngg{support bounds are estimated by the sample extremes $a_i=\min_{t\in T_{\text{train}}}D_{it}$ and $b_i=\max_{t\in T_{\text{train}}}D_{it}$ (the maximum-likelihood estimates for the uniform distribution). The triangular mode is estimated by matching the sample mean, letting $m_i=3\bar D_i-b_i-a_i$ (if this value lies outside the support, it is moved to the nearest point of $[a_i+\delta_i,\, b_i-\delta_i]$ with $\delta_i = 10^{-6}(b_i-a_i)$, to ensure that $a_i < m_i < b_i$).} %the empirical distribution histogram with ten equally sized bins. %All data is based on the Online Retail dataset~\cite{Chen2012}. 
% \ngg{CHECK THE FOLLOWING for $c_i$ and $s_i$ - IT DOES NOT MATCH JULIA CODE}
 Product costs are %estimated as uniform random variable in  $[10/14,10/11]$ 
 \ngg{set} as a \ngg{fixed factor} of the  product retail prices \ngg{given in the dataset}; \ngg{specifically for each $i\in N$,  $c_i=10/19\cdot p_i$ and $s_i=0.4 c_i$}. %Salvage values are \ngg{set as 40\% of the unit costs.
 %estimated to be factors distributed uniformly at random in $[-0.9,0.9]$ of the costs. 
 
 %with  %$\ell_{\text{train}}$ periods for training and a subsequent $\ell_{\text{test}}\leq \ell_{\text{train}} $ periods for testing. 

\paragraph{Performance measures.} In our experiments we compare the formulations with respect to the empirical solution quality evaluated on unseen demand period $t$, given by the empirical newsvendor loss function
\begin{equation}\label{eq:lossfunc}
\ngg{\ell}(D,x^*,t) = \sum_{i\in N}(p_i-c_i)(D_{it}-x^*_{i})_+ + \sum_{i\in N}(c_i-s_i)(x^*_{i}-D_{it})_+
\end{equation}
in different demand data settings, 
where $x^*$  
is a solution of a multiproduct optimization problem that uses only training data $T_{\text{train}}\subseteq \{1,\ldots,t-1\}$. %, where the loss function is evaluated on the test data $T=T_{\text{test}}$, which is a singleton in our current experiments. 
Note that this is similar to the cost-minimization objective given the realized demands as in the empirical  newsvendor formulation~\eqref{DATADRIVENFORM}, summing the terms corresponding to underage and overage costs. (Note also that the model-based formulations with a  profit-maximization objective~\eqref{MULTPRODNAIVE} are known to be equivalent%from an optimization objective
\tgg{, as optimization problems}, to the minimization of the sum of overage and underage costs.)

%In preliminary experiments with the triangular distribution formulation~\eqref{TRIANGFORM} and the Online Sales dataset, it seemed to outperform the uniformly distributed demand formulation~\eqref{UNIFORMFORM} but it did not appear to match the performance of the distribution-free and data-driven models. Due to the relatively excessive running time of solving~\eqref{TRIANGFORM} in this case we completed the experiments and show results only for the distribution-based model~\eqref{UNIFORMFORM} as a basis for comparison with the distribution-free model~\eqref{DISTFREEFORM} and data-driven model~\eqref{DATADRIVENFORM}.

In our rolling-window evaluation scheme, loss function \ngg{$\ell$}, given by~\eqref{eq:lossfunc}, is computed for each test period $t$, based on which the summary statistics like the average loss over all test sets are collected. %Next these are summarized for each method over the multiple test sets (i.e., time windows) in Table~\ref{table:costvsk}. 
%\subsection{Predictive Performance with Demands Distributed by other Distributions and Real Datasets}
%Table~\ref{table:costvsk} 

\begin{figure}[H]
	\centering
	\begin{subfigure}[t]{0.325\textwidth}
		\includegraphics[scale=0.5]%
        {"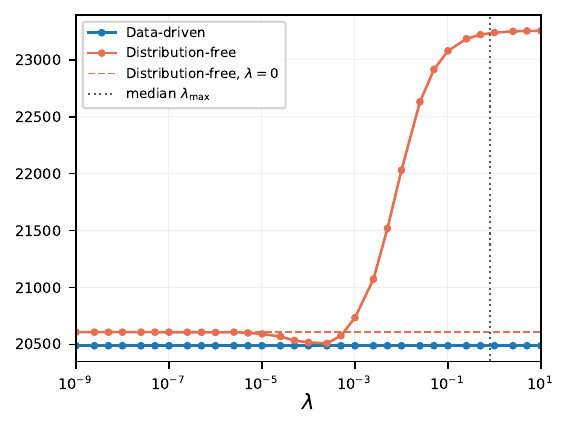"}%{"./FIGURES/Plot_Lambda_k=1_T=inc_K=40_gap=0.0001_TL=3.pdf"}
		\caption{Using an increasing training set size}
	\end{subfigure}
	\begin{subfigure}[t]{0.325\textwidth}
		\includegraphics[scale=0.5]%
        {"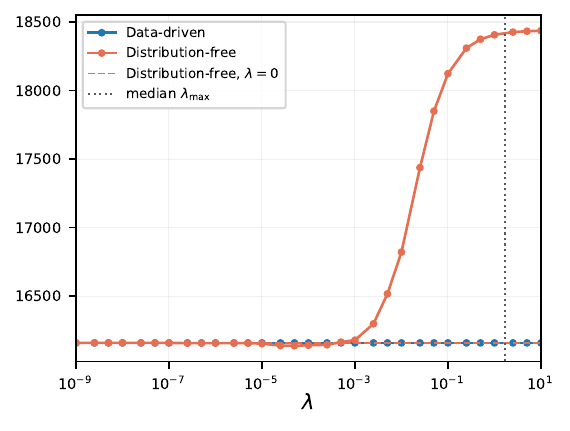"}%{"./FIGURES/Plot_Lambda_k=1_T=20_K=40_gap=0.0001_TL=3.pdf"}
		\caption{$\card{T_{\text{train}}}=20$}
	\end{subfigure}
	\begin{subfigure}[t]{0.325\textwidth}
		\includegraphics[scale=0.5]
        {"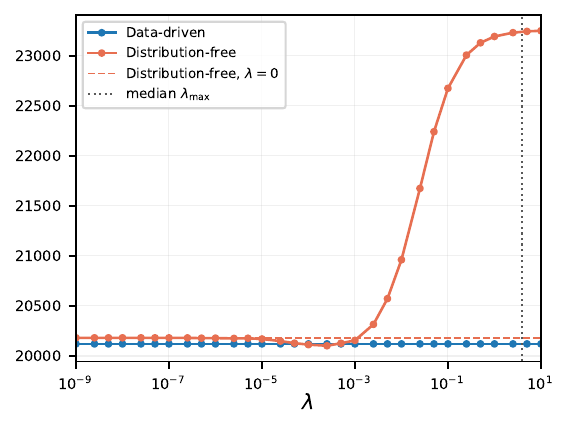"}%{"./FIGURES/Plot_Lambda_k=1_T=10_K=40_gap=0.0001_TL=3.pdf"}
		\caption{$\card{T_{\text{train}}}=10$}
	\end{subfigure}
	\caption{Average predictive performance $\ell$ (see~\eqref{eq:lossfunc}) for the distribution-free~\eqref{DISTFREEFORM} and data-driven~\eqref{DATADRIVENFORM} models on the Online Retail dataset, for varying $\lambda$ values; the penalty parameter for variance (bound) in~\eqref{DISTFREEFORM}. Here $k_i=1$ for all $i\in N$ and $K=40$. \ngg{The dashed line is the $\lambda=0$ (Scarf) model; the dotted vertical line is the median, over training windows, of $\lambda_{\max}$ computed in each run using  $\varepsilon=C/(2n)$.}\label{fig:lambdafig}}
\end{figure}

Figure~\ref{fig:lambdafig} shows the predictive performance of model~\eqref{DISTFREEFORM} for different values of the penalty coefficient $\lambda$ of the variance bound term in the objective function% in~\eqref{DISTFREECONICFORM}
. \ngg{The predictive performance is given by the average loss~\eqref{eq:lossfunc} over all test sets. The experiments varying the value of $\lambda$ show that incorporating a positive variance penalty in the objective improves the average loss function on the test sets. It reaches a minimum for $\lambda\in (5\cdot 10^{-5},2.5\cdot 10^{-4})$ in all three settings. For $|T_{\text{train}}| = 10,20$, values of $\lambda$ in this range outperform the data-driven model on the test data. For the increasing window, the best distribution-free loss remains marginally above the data-driven loss.}  
%It appears to reach a minimum for $\lambda\approx  \ngg{10^{-4}}$ in all three settings of $\card{T_{\text{train}}}=10,20$, and the incrementally increasing window size. Further, in the case that $\card{T_{\text{train}}}=20$,  values of $\lambda$ that are not much larger than \ngg{$10^{-4}$} seem to outperform the data-driven model on the test data.
\ngg{The penalty parameter interval $[0,\lambda_{\max}$] derived in Section~\ref{sec:distfree} provides
a data-dependent guideline for determining the range for sensitivity analysis or cross-validation tuning of the parameter $\lambda$. The loss rises steeply above $10^{-3}$ % the distribution-free model outperforms the data-driven model for $|T_\text{train}|= 10,20$.  The loss
and levels off at its maximum near the median $\lambda_{\max}$ derived in  Section~\ref{sec:distfree}, beyond which order quantities vanish.}

\tgg{
%The strong-regularization threshold 
The fact that the additional variance term can help to improve the empirical performance suggests that other than modeling risk, the variance term may assume a role similar to regularization terms in other predictive models. For example, in constructing Markowitz portfolio models, incorporating an $L_2$-norm regularization term (equivalently adding a positive diagonal to the covariance matrix) in the objective function is known to improve the out-of-sample empirical performance~\citep{Ban2018}. In contrast, in newsvendor models regularization has been introduced in the data-driven context~\citep{Ban2019}, where sparsity-promoting $L_1$-norm regularization has been found to contribute the most to improving the predictive performance. This is found in a setting where a large number of features are introduced into the problem data (e.g., market outlook or weather-related features).}

\begin{figure}[H]
	\centering
		\begin{subfigure}[t]{0.32\textwidth}
\includegraphics[scale=0.5]
{"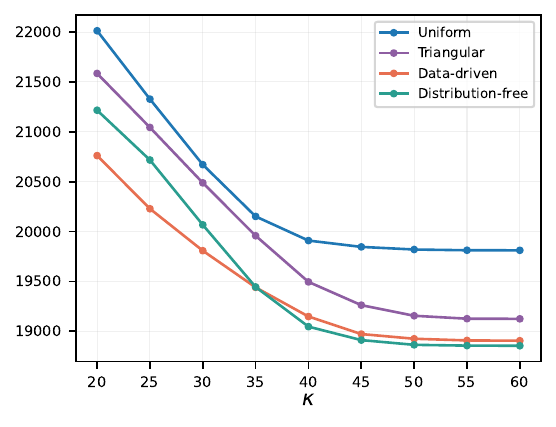"}%{"./FIGURES/Plot_K_T=inc_gap=0.0001_TL=3_lambda=1e-8.pdf"}
\caption{Using an increasing training set size}
\end{subfigure}\hspace{.1cm}
	\begin{subfigure}[t]{0.32\textwidth}
	\includegraphics[scale=0.5]%
    {"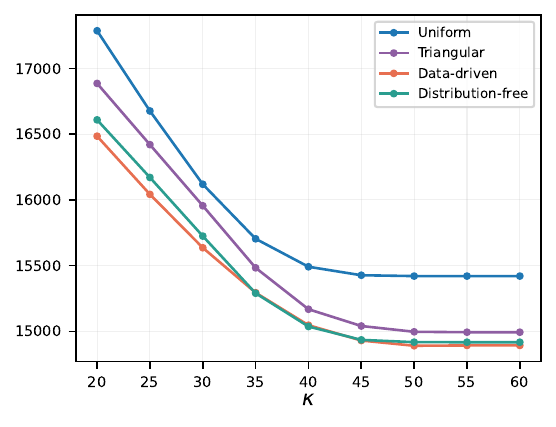"}%{"./FIGURES/Plot_K_T=20_gap=0.0001_TL=3_lambda=1e-8.pdf"}
	\caption{Using a fixed training set size $\card{T_{\text{train}}}=20$}
\end{subfigure}	\hspace{.1cm}
	\begin{subfigure}[t]{0.32\textwidth}
	\includegraphics[scale=0.5]%
    {"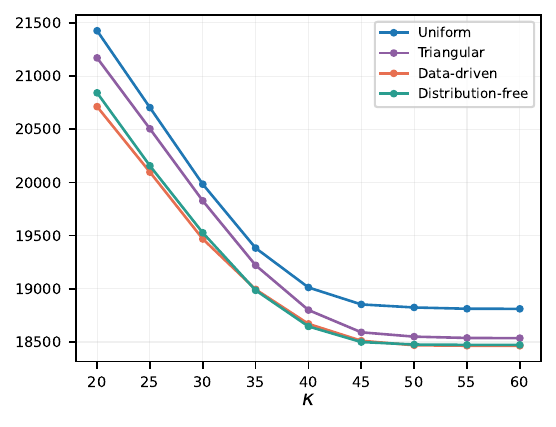"}%{"./FIGURES/Plot_K_T=10_gap=0.0001_TL=3_lambda=1e-8.pdf"}
	\caption{Using a fixed training set size $\card{T_{\text{train}}}=10$}
\end{subfigure}	
	\caption{Average predictive performance $\ell$ (see~\eqref{eq:lossfunc}) of the different models on the Online Retail dataset (on the vertical axis), for $k_i$ values that are correlated with profits and varying values of $\kappa$. For the distribution-free model $\lambda=\ngg{10^{-4}}$.\label{fig:kfig}}
\end{figure}

%\ngg{Figures~\ref{fig:keq1fig} and~\ref{fig:kfig} also include the triangular-demand formulation~\eqref{TRIANGFORM} (solved with the Lagrangian cut method of Section~\ref{sec:cuts}). Its loss lies between that of the uniform model~\eqref{UNIFORMFORM} and those of the distribution-free and data-driven models.} 
\tgg{Figure%s~\ref{fig:keq1fig} and
~\ref{fig:kfig} compares the uniform-demand model~\eqref{UNIFORMFORM}, the triangular-demand model~\eqref{TRIANGFORM}, and the distribution-free model~\eqref{DISTFREEFORM}, 
%all solved with the Lagrangian cut method of Section~\ref{sec:cuts},
with the data-driven model~\eqref{DATADRIVENFORM}%solved by Gurobi
. The loss of the triangular model lies between that of the uniform model and those of the distribution-free and data-driven models.}
In Figure~\ref{fig:kfig} the $k_i$'s are defined according to~\eqref{eq:kidefn}. The figure %Figure~\ref{fig:kfig} 
shows the predictive performance, given by the average loss~\eqref{eq:lossfunc} as evaluated on the test sets for different values of~$\kappa\in\{20,25,\ldots,60\}$ (note that the number of products in an optimal solution would typically increase in $\kappa$). The figure provides some evidence that \ngg{tightening the fixed-cost budget  %constraining the number 
%of \tgg{products 
(smaller $\kappa$) may further improve the relative performance of the data-driven method compared with model-based methods. The distribution-free model marginally outperforms the data-driven method as 
$\kappa$, and hence the number of products, exceeds some threshold.}
%, in some cases,} %result in a lower cost on the test data, even though tighter constraints reduce the optimal objective value or training data profitability (since it is a tightening of the feasible region). 

%The table presents predictive performance results for all methods for varying values of $\kappa$ which determines the value of $K$ as a proportion of $\sum_{i\in N}k_i$ (see Section~\ref{sec:compruntimeexp}), and accordingly the number of products that are stocked in an optimal solution.

\section{Conclusions}

We have considered formulations for multiproduct newsvendor with a \ngg{fixed-cost budget} constraint that limits the choice of product types, under uniformly and triangular distributed demands as well as in a distribution-free setting. %We have demonstrated that although these problems are all NP-hard 
% error 45 correction, 26.10:
We have \ngg{shown that the problem is NP-hard for any demand distribution; for the distribution-free model, NP-hardness is not formally established, although the reduction of Proposition~\ref{prop:complex1} strongly suggests it. Nevertheless, 
%\ngg{(note that although the hardness of the distribution-free problem is not formally established it is strongly suggested by the method used for proving Proposition 2 in the case of general fixed-cost coefficients)}, %realistically
moderately} sized instances of these problems can be solved effectively, \ngg{in particular by the proposed Lagrangian cut method, which solved all test instances in under 1.5 seconds on average, and, for uniformly distributed demands, also by the perspective reformulation.}  
%can be solved effectively \ngg{especially} when reformulated following the perspective reformulation technique. 
We have shown how to apply this reformulation technique to three problem settings (demand distribution assumptions), leading to mixed-integer second-order cone programming (MISOCP) formulations. In particular, to apply our reformulation technique in the distribution-free setting we have extended the model to include a variance-bound term that resembles $L_2$ regularization but is well justified from a model-based point of view.  
%All of 
\ngg{The} resulting MISOCP formulations are more efficiently solved in practice compared with the original big-M formulations \ngg{for uniformly distributed demands, but %this improvement is less apparent
%\ngg{it does not show any improvement in solving the problem with} 
\tgg{not consistently so for}
triangular and distribution-free demands. We have also 
\tgg{proposed a Lagrangian cut method that exploits }
%formulated the general problem using a dual-based decomposition approach exploiting %submodularity
\ngg{the separability} of the %newsvendor profit given the selected subset of
\ngg{problem by} product.}

%Finally, we show that the distribution-free formulation outperforms a data-driven formulation as well as the two distribution-based formulations using real data. 

To further motivate the use of our proposed models, we evaluated their predictive performance using real publicly available sales data. 
The standard distribution-free model demonstrates improved empirical performance when augmented with the variance-bound penalty term that we suggest. While the use of similar $L_2$ regularization is well established for applying data-driven models, our evidence parallels recent observations on the advantages of regularization in model-based portfolio optimization \citep{Ban2018}. In our experiments this distribution-\ngg{free} model \tgg{approximately} matches
%\ngg{, and with fixed training dataset sizes ($|T_{\text{train}}| = 10,20$), slightly improves on}
the performance of a data-driven model\tgg{, marginally improves on it with fixed training dataset sizes ($|T_{\text{train}}| = 10,20$),}
and outperforms the other model-based alternatives. Finally, we propose an extension of our general model to have multiple display constraints, which may apply for example to online sales with multiple product promotion levels.

\ngg{Applications for our model arise when assortment decisions need to be closely integrated with operational efficiency, for example in tight retail spaces in airports. Applications may also include online stores that typically select a small set of products to receive a special promotional effort. Finally, specialty stores carrying a limited variety of carefully curated and highly profitable products may especially benefit from applying our model. Note that in such settings substitutability between products may not be a major factor explaining the demands of the unrelated specialty products. Also, in practice each product's demand may follow a different demand distribution. In %the experimental setting %these are distinguished
our experiments we only consider products with similar demand distributions in order to more carefully draw our conclusions in a laboratory setting.
}

In the current paper we have focused on %developing and evaluating formulations of
\ngg{formulations and exact methods for solving} constrained MPNVPs as mixed-integer %conic 
optimization problems. % In ongoing and future work we are considering heuristics to enable the solution in practice of large multiproduct newsvendor instances subject to fixed cost constraints.
\ngg{In future work we plan to investigate the problem where demand for each product may be affected by a substitution effect among other products that are selected to be stocked. We also plan to develop heuristics for solving large %multiproduct
%newsvendor
MPNVP instances with a fixed-cost budget constraint in practice.} 
%\tgg{In future work, we plan to develop heuristic algorithms to facilitate the solution of large-scale multiproduct
%newsvendor instances subject to fixed-cost budget constraints.}
\ngg{Extensions to multidimensional or multiple-choice type of knapsack constraints that apply to the choice of products would also be interesting to investigate. Such models are further motivated by deciding on alternative marketing and promotion activities for each product as described in more detail in Appendix~\ref{sec:marketalt}.}

\section*{Declaration of generative AI and AI-assisted technologies in the manuscript preparation process}
During the preparation of this work, particularly during the revision stage, the authors used Claude (Anthropic) and ChatGPT (OpenAI) for identifying related literature, editing text, and checking proofs, as well as for coding the algorithms. The authors reviewed and edited the output as needed and take full responsibility for the content of the published article.

\bibliographystyle{apalike}
\bibliography{cq}

\appendix

\section{Hyperbolic Constraints as SOC Constraints}\label{REFORMSEC}
For $i\in N$, $x_i,w_i,\ngg{u_i}\geq 0$ \ngg{and $z_i \in \{0, 1\}$,} the hyperbolic constraints
\begin{align*}
x_i^2\leq \ngg{u_i}z_i && \text{ and } && \ngg{u_i^2}\leq x_iw_i
\end{align*}  ensure that \ngg{there is an} optimal solution satisf\ngg{ying} $u_i=x_i^2$ and $w_i=x_i^3$, and $z_i=1$ if and only if $x_i>0$. Using a technique similar to the one applied in~\cite{Akturk09} to machine scheduling assignment and the general technique described in~\cite{Gunluk10} for MIQPs, these hyperbolic constraints can be restated as the second-order cone constraints
\begin{align*}
\vectornorm{(2x_i,\ngg{u_i}-z_i)}\leq \ngg{u_i}+z_i && \text{ and } && \vectornorm{(\ngg{2u_i},x_i-w_i)} \leq x_i+w_i.
\end{align*}
This is used to obtain convex MISOCP formulations; for example from~\eqref{UNIFORMFORM} by \ngg{appending}~\eqref{HYPERBOLEA}. %by the corresponding second-order cone constraint. 

\ngg{
\section{ Comparison to MINLP model based on \cite{Chernonog2018}}\label{app:triangularcomp}

In this section we compare the performance of solving the MPNVP with triangular distributed demands using the conic big-M and perspective variants of model~\eqref{TRIANGFORM} versus a nonlinear formulation having a \ngg{globally nonconcave}  cubic objective \ngg{(being maximized)} as considered in~\cite{Chernonog2018}, supplemented with the additional fixed-cost constraint~\eqref{constr:PRODUCTYPE} that is the subject of the current paper. Since the strongly correlated instances generated for Tables~\ref{table:uniform_compute}--\ref{tab:strongly-correlated-distribution-free-005} with small $\epsilon$ appeared to be too challenging for a general MINLP solver, here we experimented with generally easier instances in which we set $\epsilon$ in~\eqref{eq:kidefn} to a larger value in  generating $k_i$ for $i\in N$, in particular $\epsilon=\max_{l\in N}\tilde \pi_l/10$. The results are shown in Table~\ref{tab:triangular-2018-comparison}. 

\begin{table}[htbp]
\centering
\caption{\ngg{Computational running-time comparison for triangular-distributed
demands. The Gurobi big-M and perspective formulations are compared with the
2018 cubic MINLP formulation solved by SCIP.  The relative optimality-gap
target is $0.001$ ($0.1\%$), with a one-hour time limit per solve. Here ``avg.'' refers to average and ``inc. lim.'' refers to including runs reaching the time limit.}}
\label{tab:triangular-2018-comparison}
\resizebox{\textwidth}{!}{%
%\begin{tabular}{lllrrrrrr}
%\toprule
%Formulation & Metric & Statistic
%  & $n=100$ & $n=200$ & $n=300$ & $n=400$ & $n=500$ & $n=600^{\dagger}$ \\

\begin{tabular}{lllrrrrrr}
\toprule
Formulation/  & &  & \multicolumn{6}{c}{$n$}\\
\cmidrule{4-9}
%\toprule
Method & Measure & Statistic &  \multicolumn{1}{c}{$100$} & \multicolumn{1}{c}{$200$} & \multicolumn{1}{c}{$300$} & \multicolumn{1}{c}{$400$} & \multicolumn{1}{c}{$500$} & \multicolumn{1}{c}{$600$} \\
\midrule
  \multirow{5}{*}{Big-M} & Time (s) & Avg. & $7.206\mathrm{E}{-1}$ & $1.525\mathrm{E}{+0}$ & $2.237\mathrm{E}{+0}$ & $1.703\mathrm{E}{+0}$ & $3.136\mathrm{E}{+0}$ & $3.775\mathrm{E}{+0}$ \\
   & Time (s) & Avg. inc. lim. & $7.206\mathrm{E}{-1}$ & $1.525\mathrm{E}{+0}$ & $2.237\mathrm{E}{+0}$ & $1.703\mathrm{E}{+0}$ & $3.136\mathrm{E}{+0}$ & $3.775\mathrm{E}{+0}$ \\
   & B\&B Nodes & Avg. & $7.417\mathrm{E}{+1}$ & $8.787\mathrm{E}{+1}$ & $1.126\mathrm{E}{+2}$ & $4.323\mathrm{E}{+1}$ & $1.050\mathrm{E}{+2}$ & $8.397\mathrm{E}{+1}$ \\
   & B\&B Nodes & Avg. inc. lim. & $7.417\mathrm{E}{+1}$ & $8.787\mathrm{E}{+1}$ & $1.126\mathrm{E}{+2}$ & $4.323\mathrm{E}{+1}$ & $1.050\mathrm{E}{+2}$ & $8.397\mathrm{E}{+1}$ \\
   & Time Limit & Number & $0$ & $0$ & $0$ & $0$ & $0$ & $0$ \\
\midrule
  \multirow{5}{*}{Perspective} & Time (s) & Avg. & $6.856\mathrm{E}{-1}$ & $1.863\mathrm{E}{+0}$ & $2.040\mathrm{E}{+0}$ & $1.584\mathrm{E}{+0}$ & $2.425\mathrm{E}{+0}$ & $2.494\mathrm{E}{+0}$ \\
   & Time (s) & Avg. inc. lim. & $6.856\mathrm{E}{-1}$ & $1.863\mathrm{E}{+0}$ & $2.040\mathrm{E}{+0}$ & $1.584\mathrm{E}{+0}$ & $2.425\mathrm{E}{+0}$ & $2.494\mathrm{E}{+0}$ \\
   & B\&B Nodes & Avg. & $8.430\mathrm{E}{+1}$ & $1.354\mathrm{E}{+2}$ & $1.080\mathrm{E}{+2}$ & $5.347\mathrm{E}{+1}$ & $9.957\mathrm{E}{+1}$ & $5.620\mathrm{E}{+1}$ \\
   & B\&B Nodes & Avg. inc. lim. & $8.430\mathrm{E}{+1}$ & $1.354\mathrm{E}{+2}$ & $1.080\mathrm{E}{+2}$ & $5.347\mathrm{E}{+1}$ & $9.957\mathrm{E}{+1}$ & $5.620\mathrm{E}{+1}$ \\
   & Time Limit & Number & $0$ & $0$ & $0$ & $0$ & $0$ & $0$ \\
\midrule
  \multirow{5}{*}{2018 cubic MINLP} & Time (s) & Avg. & $2.567\mathrm{E}{+2}$ & $2.105\mathrm{E}{+2}$ & $8.600\mathrm{E}{+1}$ & $7.200\mathrm{E}{+1}$ & $1.407\mathrm{E}{+2}$ & $6.830\mathrm{E}{+2}$ \\
   & Time (s) & Avg. inc. lim. & $9.253\mathrm{E}{+2}$ & $2.357\mathrm{E}{+3}$ & $2.897\mathrm{E}{+3}$ & $2.777\mathrm{E}{+3}$ & $2.562\mathrm{E}{+3}$ & $3.211\mathrm{E}{+3}$ \\
   & B\&B Nodes & Avg. & $1.040\mathrm{E}{+4}$ & $4.881\mathrm{E}{+3}$ & $4.875\mathrm{E}{+2}$ & $4.329\mathrm{E}{+1}$ & $2.366\mathrm{E}{+2}$ & $7.774\mathrm{E}{+3}$ \\
   & B\&B Nodes & Avg. inc. lim. & $5.748\mathrm{E}{+4}$ & $5.773\mathrm{E}{+4}$ & $4.071\mathrm{E}{+4}$ & $3.282\mathrm{E}{+4}$ & $2.919\mathrm{E}{+4}$ & $3.053\mathrm{E}{+4}$ \\
   & Time Limit & Number & $6$ & $19$ & $24$ & $23$ & $21$ & $26$ \\
\bottomrule
\end{tabular}%
}

\vspace{0.5em}

\end{table}

}

\section{Extension - Choice of Marketing Alternatives and Promoted Products}\label{sec:marketalt}

In previous sections we focused on the case under which each ordered product is displayed. In this section we distinguish between two types of decisions: an ``ordering decision'' and a ``display decision''. According to~\cite{Hubner2017} and \cite{kok2007demand},  customer demand for an item increases as the display is enlarged for that item. In particular, \cite{Hubner2017} consider store displays where the number of items in the first row of a shelf (for example in a grocery store) needs to be decided. In the current extension there are multiple product-type constraints and products that can be more aggressively marketed on the homepage or showroom appear as two product copies: including one with more demand but also a higher fixed cost in the showroom/homepage constraint. A ``conflict constraint'' enforces that only one of the product options can be selected. 

The model then involves decision variables $x_{ij}$ and $z_{ij}\in \{0,1\}$ for each $i\in N$ and $j\in J$ where $J$ is the set of marketing alternatives.
Then the general version of~\eqref{MULTPRODNAIVE} is
\begin{subequations}
	\begin{align}
	& \max && \sum_{i\in N}\sum_{j\in J} \pi_{ij}(x_{ij})\\
	& \text{s.t.} && \sum_{j\in J}\sum_{i\in N}x_{ij}\leq C \\
	& && x_{ij}\leq M_{ij}z_{ij} && i\in N, j\in J\\
	& && \sum_{i\in N}k_{ij}z_{ij} \leq K_j && j\in J\\
	& && \sum_{j\in J}z_{ij} \leq 1 && i\in N\label{constr:marketingalternative}\\
	& && x\geq 0, z\in\{0,1\}^{n\times \card{J}}.
	\end{align}	
\end{subequations}
The constraints~\eqref{constr:marketingalternative} enforce that for each product $i\in N$ it must be marketed in at most one of the alternatives in $J$. Each of the alternatives $j\in J$ corresponds to a different profit function $\pi_{ij}$ and %website and/or showroom display
\ngg{fixed} cost  $k_{ij}$ \ngg{(e.g., website and/or showroom display cost)} out of the total available resource $K_j$.  

\end{document}